\pdfoutput=1
\documentclass[11pt,reqno]{amsart}

\usepackage{amsmath,amssymb,amsthm,amsfonts}
\usepackage{mathrsfs}
\usepackage{mathtools}
\usepackage{xcolor}
\usepackage{hyperref}
\usepackage[margin=1.1in]{geometry}

\hypersetup{
  colorlinks=true,
  linkcolor=blue!60!black,
  citecolor=green!50!black,
  urlcolor=blue!60!black
}

\numberwithin{equation}{section}

\newtheorem{theorem}{Theorem}[section]
\newtheorem{proposition}[theorem]{Proposition}
\newtheorem{lemma}[theorem]{Lemma}
\newtheorem{corollary}[theorem]{Corollary}

\theoremstyle{definition}

\theoremstyle{remark}
\newtheorem{remark}[theorem]{Remark}

\newcommand{\C}{\mathbb{C}}
\newcommand{\D}{\mathbb{D}}
\newcommand{\N}{\mathbb{N}}
\newcommand{\Pset}{\mathbb{P}}
\newcommand{\R}{\mathbb{R}}
\newcommand{\T}{\mathbb{T}}
\newcommand{\Z}{\mathbb{Z}}
\newcommand{\Hp}{\mathscr{H}}
\newcommand{\B}{\mathcal{B}}
\newcommand{\BMOA}{\mathrm{BMOA}}
\newcommand{\VMOA}{\mathrm{VMOA}}
\newcommand{\Teq}{T^{\mathrm{eq}}}
\newcommand{\supp}{\operatorname{supp}}
\newcommand{\Id}{\mathrm{Id}}

\title[Volterra Operators  on $\mathscr{H}^p$ with Even Exponents]{Volterra Operators Bounded Precisely for Even Exponents on Hardy Spaces of Dirichlet Series}

\author{Zerong Li}
\address{School of Mathematics and Statistics, Wuhan University, Wuhan 430072, China}
\email{2023302012015@whu.edu.cn}

\author{Maofa Wang}
\address{School of Mathematics and Statistics, Wuhan University, Wuhan 430072, China}
\email{mfwang.math@whu.edu.cn}

\date{\today}


\begin{document}

\begin{abstract}
Given any infinite set of primes $\mathcal{P}_0 \subseteq \Pset$, we construct a Dirichlet series $g \in \Hp_0^2$, supported on integers generated by $\mathcal{P}_0$, such that the Volterra operator $T_g$ is bounded on the Hardy space $\Hp^p$ ($0 < p \le \infty$) if and only if $p$ is a positive even integer. At every even exponent $p = 2m$, $T_g$ is compact on $\Hp^{2m}$ and lies in the operator-norm closure in $\B(\Hp^{2m})$ of Volterra operators with Dirichlet-polynomial symbols; at every finite non-even exponent $p \in (0,\infty) \setminus 2\N$, explicit unit Dirichlet polynomials yield diverging images under $T_g$ and diverging Carleson area integrals, while $g \notin \Hp^\infty$ rules out boundedness on $\Hp^\infty$. This answers Question~1 of Brevig, Perfekt and Seip in the negative.

The construction uses a Laguerre moment identity for the exponential distribution, combined with a Gaussian approximation on the torus, auxiliary variables matching the Volterra degree damping to control the full $\Hp^2$ operator norm, and a prime-power substitution transferring the Hilbert-space bound via an orthogonal residue-class decomposition. An analogous construction yields an equal-speed radial Volterra operator on $H^p(\D^\infty)$ ($0 < p \le \infty$) that is bounded---but not compact---precisely for $p \in 2\N$. As an application, a single concrete Volterra operator and explicit polynomial witnesses recover the failure of complex interpolation, real interpolation, and $K$-closedness between even exponents at every intermediate non-even exponent, as well as the divergence of finite-polydisc interpolation constants.
\end{abstract}

\maketitle

\section{Introduction}

Let $\D$ be the open unit disc and $\T := \partial \D$. For an analytic function $g$ on $\D$, the classical Volterra-type integration operator is defined by
\[
T_g f(z) := \int_0^z f(w) g'(w)\,dw, \qquad z \in \D.
\]
By the celebrated theorems of Pommerenke \cite{Pommerenke1977} ($p=2$), Aleman and Siskakis \cite{AlemanSiskakis1995} ($1 \le p < \infty$), and Aleman and Cima \cite{AlemanCima2001} ($0 < p < 1$), both boundedness and compactness of $T_g$ on the classical Hardy spaces $H^p(\D)$ are completely independent of the exponent $0 < p < \infty$:
\[
T_g : H^p(\D) \to H^p(\D) \text{ is bounded} \iff g \in \BMOA(\D),
\]
\[
T_g : H^p(\D) \to H^p(\D) \text{ is compact} \iff g \in \VMOA(\D).
\]

In the setting of Hardy spaces $\Hp^p$ of ordinary Dirichlet series---introduced by Hedenmalm, Lindqvist and Seip \cite{HedenmalmLindqvistSeip1997} for $p=2$ and by Bayart \cite{Bayart2002} for general $0 < p < \infty$---the corresponding Volterra operator was systematically investigated by Brevig, Perfekt and Seip \cite{BrevigPerfektSeip2019}. For a Dirichlet series $g(s) = \sum_{n \ge 2} b_n n^{-s} \in \Hp_0^2$ (normalized by $g(+\infty) = 0$), the Volterra operator $T_g$ is defined on Dirichlet polynomials $f$ by
\begin{equation}\label{eq:Tg-def}
T_g f(s) := -\int_s^{+\infty} f(w) g'(w)\,dw = -\int_0^\infty f(s+\sigma) g'(s+\sigma)\,d\sigma, \qquad s \in \C_{1/2},
\end{equation}
where $\C_\theta := \{s \in \C : \operatorname{Re} s > \theta\}$. Brevig, Perfekt and Seip \cite[Theorem 5.1]{BrevigPerfektSeip2019} characterized the boundedness of $T_g$ on $\Hp^p$ ($0 < p < \infty$) by the Carleson embedding inequality for the weighted area integral
\begin{equation}\label{eq:Ip-def}
I_p(g, f) := \int_0^\infty \int_{\T^\infty} |f_\chi(\sigma)|^p |g'_\chi(\sigma)|^2\,dm_\infty(\chi)\,\sigma\,d\sigma,
\end{equation}
where $f_\chi$ denotes the vertical limit function associated with $\chi \in \T^\infty$ (see Section~\ref{sec:prelim}). They also proved \cite[Theorem 5.3 and Section 7]{BrevigPerfektSeip2019} that $g \in \BMOA(\C_0)$ (respectively, $g \in \VMOA(\C_0)$) is sufficient for $T_g$ to be bounded (respectively, compact) on $\Hp^p$ for all $0 < p < \infty$; subsequent weak-product, integration and area-operator perspectives were developed in \cite{BrevigPerfekt2016, ChenWang2023, ChenWangYuan2025, ChenWangYuan2026}.

Unlike the one-variable theory, however, membership in $\BMOA(\C_0)$ is not necessary for boundedness on $\Hp^2$, and the dependence of boundedness on the Hardy exponent $p$ remained open. In particular, Brevig, Perfekt and Seip \cite[Question 1]{BrevigPerfektSeip2019} asked whether boundedness of $T_g$ on $\Hp^2$ implies boundedness on every $\Hp^p$, $0 < p < \infty$. On the Hardy subspace generated by a fixed finite set of primes, boundedness of $T_g$ is independent of $0 < p < \infty$ \cite[Corollary 6.5]{BrevigPerfektSeip2019}; consequently, any counterexample must genuinely use infinitely many primes, amplifying the $H^p/H^2$ norm ratio on finite polydiscs before assembling blocks on infinitely many disjoint prime sets.

\subsection*{Main results}

Let $\Pset$ denote the set of prime numbers, and write $2\N := \{2, 4, 6, \dots\}$. For any subset $\mathcal{P}_0 \subseteq \Pset$, we denote by $\Hp^p(\mathcal{P}_0)$ the closed subspace of $\Hp^p$ consisting of Dirichlet series supported on integers whose prime divisors all belong to $\mathcal{P}_0$ (so $\Hp^p(\Pset) = \Hp^p$). Our main theorem answers \cite[Question 1]{BrevigPerfektSeip2019} in the negative, and the same symbol also yields unboundedness at the endpoint $p = \infty$: a single symbol can realize precisely the set of positive integer multiples of $2$ as its set of boundedness (and compactness) exponents for $0 < p \le \infty$.

\begin{theorem}\label{thm:main}
Let $\mathcal{P}_0 \subseteq \Pset$ be any infinite set of primes. There exists a Dirichlet series $g = \sum_{n \ge 2} b_n n^{-s} \in \Hp_0^2 \cap \Hp^2(\mathcal{P}_0)$ such that, for every $0 < p \le \infty$, the following statements are equivalent:
\begin{enumerate}
\item[(i)] $T_g : \Hp^p \to \Hp^p$ is bounded;
\item[(ii)] $T_g : \Hp^p \to \Hp^p$ is compact;
\item[(iii)] $p \in 2\N$.
\end{enumerate}
Moreover, the following additional properties hold:
\begin{enumerate}
\item[(a)] For every integer $m \ge 1$, the operator $T_g$ belongs to the operator-norm closure in $\B(\Hp^{2m})$ of Volterra operators with Dirichlet-polynomial symbols supported on integers generated by $\mathcal{P}_0$.
\item[(b)] For every finite non-even exponent $p \in (0,\infty) \setminus 2\N$, there exists a sequence of explicit Dirichlet polynomials $\{f_{n,p}\}_{n \ge 1}$ in $\Hp^p(\mathcal{P}_0)$ (constructed in Section~\ref{sec:proof-main}) such that
\[
\|f_{n,p}\|_{\Hp^p} = 1, \qquad \|T_g f_{n,p}\|_{\Hp^p} \ge 2^n, \qquad I_p(g, f_{n,p}) \ge 4^n
\]
for infinitely many integers $n \ge 1$.
\end{enumerate}
\end{theorem}

Combining Theorem~\ref{thm:main} with the Carleson embedding characterization of Brevig, Perfekt and Seip \cite[Theorems 5.1 and 5.3, Section 7]{BrevigPerfektSeip2019} (together with the vanishing Carleson criterion for compactness in \cite[Theorem 6.2]{ChenWangYuan2026}) immediately yields the following consequence for the measure $d\nu_g(\chi,\sigma) := |g'_\chi(\sigma)|^2 \sigma\,d\sigma\,dm_\infty(\chi)$ on $\T^\infty \times (0,\infty)$.

\begin{corollary}\label{cor:carleson}
For the Dirichlet series $g \in \Hp_0^2$ of Theorem~\ref{thm:main}, we have $g \notin \BMOA(\C_0)$. Moreover, for every $0 < p < \infty$, the following statements are equivalent:
\begin{enumerate}
\item[(i)] the Carleson embedding $f \mapsto f_\chi(\sigma)$ from $\Hp^p$ into $L^p(\T^\infty \times (0,\infty), d\nu_g)$ is bounded;
\item[(ii)] this Carleson embedding is compact;
\item[(iii)] $p \in 2\N$.
\end{enumerate}
\end{corollary}

As an application of Theorem~\ref{thm:main}, we obtain a concrete operator-theoretic witness to the failure of interpolation on the scale $\Hp^p$ (see Section~\ref{sec:interpolation} for the interpolation notions recalled below). In one complex variable, the classical Hardy spaces $H^p(\D)$ form both a complex and a real interpolation scale, and for $0 < p_0 < p_1 \le \infty$ the couple $(H^{p_0}(\D), H^{p_1}(\D))$ is $K$-closed in $(L^{p_0}(\T), L^{p_1}(\T))$ \cite{Jones1983, Pisier1992}. On a fixed finite polydisc $\D^\nu$, boundedness of the $\nu$-dimensional Riesz projection on $L^q(\T^\nu)$ ($1 < q < \infty$) still yields $[H^{p_0}(\D^\nu), H^{p_1}(\D^\nu)]_\theta = (H^{p_0}(\D^\nu), H^{p_1}(\D^\nu))_{\theta,p} = H^p(\D^\nu)$ for $1 < p_0 < p_1 < \infty$ and $\frac{1}{p} = \frac{1-\theta}{p_0} + \frac{\theta}{p_1}$, with equivalence constants depending on $\nu$. In infinite dimension, however, the Riesz projection is unbounded on $L^q(\T^\infty)$ for every $q \neq 2$ (cf.\ \cite{BondarenkoBrevigSaksmanSeip2019}). Bayart and Masty\l o \cite{BayartMastylo2019} showed that classical real and complex interpolation fail in general on $\Hp^p \cong H^p(\T^\infty)$; more recently, Andersson \cite{Andersson2026} constructed abstract linear operators---densely defined on $H^p(\T^\infty)$ for $1 \le p < \infty$ and weak-$*$ densely defined on $H^\infty(\T^\infty)$---that extend boundedly to $H^p(\T^\infty)$ precisely for $p$ in any prescribed set $A \subseteq [1,\infty]$ with $A \setminus \{\infty\}$ closed in $[1,\infty)$, establishing failure of interpolation for all $1 \le p_0 < p < p_1 \le \infty$. In particular, $A = 2\N$ satisfies this condition. Whereas Andersson's operators are unconstrained general linear operators,
a Volterra operator $T_g$ is rigidly constrained by its integral formula
\eqref{eq:Tg-def} and convolution kernel: writing
$E(g) := \{p \in (0,\infty) : T_g \text{ is bounded on } \Hp^p\}$,
the Carleson embedding criterion automatically forces
$p \in E(g) \implies mp \in E(g)$ for every $m \in \N$
\cite[Theorem~5.1 and (5.10)]{BrevigPerfektSeip2019}. Theorem~\ref{thm:main} shows that even under this rigid Volterra structure, a single symbol can realize $2\N$ exactly, extend the unboundedness across $0 < p < 1$, and yield compactness at every even exponent. Between any two distinct even exponents, this shows that failure of interpolation (including strict containment and failure of $K$-closedness) is already witnessed at every intermediate non-even exponent by a single classical Volterra operator and explicit tensor-product polynomials.

\begin{corollary}\label{cor:interpolation}
Let $\mathcal{P}_0 \subseteq \Pset$ be any infinite set of primes. Fix integers $1 \le m_0 < m_1$ and any non-even exponent $p \in (2m_0, 2m_1) \setminus 2\N$, and let $\theta \in (0,1)$ satisfy $\frac{1}{p} = \frac{1-\theta}{2m_0} + \frac{\theta}{2m_1}$. Then the following assertions hold:
\begin{enumerate}
\item[(a)] There is no exact linear interpolation functor $\mathcal{F}$ such that $\mathcal{F}(\Hp^{2m_0}(\mathcal{P}_0), \Hp^{2m_1}(\mathcal{P}_0)) = \Hp^p(\mathcal{P}_0)$ up to equivalence of norms.
\item[(b)] Both the Calder\'on complex interpolation space and the Lions--Peetre real interpolation space are strictly contained in $\Hp^p(\mathcal{P}_0)$ (even as linear sets):
\[
[\Hp^{2m_0}(\mathcal{P}_0), \Hp^{2m_1}(\mathcal{P}_0)]_\theta \subsetneq \Hp^p(\mathcal{P}_0), \qquad
(\Hp^{2m_0}(\mathcal{P}_0), \Hp^{2m_1}(\mathcal{P}_0))_{\theta, p} \subsetneq \Hp^p(\mathcal{P}_0).
\]
Specifically, along the construction stages $n \ge 1$ of Theorem~\ref{thm:main}(b) (where $n$ indexes the construction stage rather than the dimension or degree of $f_{n,p}$), there exists $c = c(m_0, m_1, p) > 0$, independent of $\mathcal{P}_0$, such that the unit polynomials $f_{n,p} \in \Hp^p(\mathcal{P}_0)$ satisfy
\[
\|f_{n,p}\|_{[\Hp^{2m_0}(\mathcal{P}_0), \Hp^{2m_1}(\mathcal{P}_0)]_\theta} \ge c\,2^n \quad \text{and} \quad
\|f_{n,p}\|_{(\Hp^{2m_0}(\mathcal{P}_0), \Hp^{2m_1}(\mathcal{P}_0))_{\theta,p}} \ge c\,2^n
\]
for infinitely many $n \ge 1$.
\item[(c)] The couple $(\Hp^{2m_0}(\mathcal{P}_0), \Hp^{2m_1}(\mathcal{P}_0))$ is not $K$-closed in $(L^{2m_0}(\T^{\mathcal{P}_0}), L^{2m_1}(\T^{\mathcal{P}_0}))$.
\end{enumerate}
\end{corollary}

Via the Bohr lift, Dirichlet polynomials correspond to analytic polynomials on finite polydiscs $\D^\nu$, under which translation $s \mapsto s + \sigma$ in \eqref{eq:Tg-def} becomes the weighted radial dilation $(z_1, \dots, z_\nu) \mapsto (p_1^{-\sigma} z_1, \dots, p_\nu^{-\sigma} z_\nu)$ with coordinate speeds $\log p_j$. Replacing these prime logarithms by a common speed $1$ gives the intermediate model of our proof, the \emph{equal-speed radial Volterra operator} $\Teq_G$ defined on analytic polynomials by integrating along the uniform radial ray $e^{-\sigma} z$ (see \eqref{eq:Teq-def}--\eqref{eq:Teq-coeff}). Passing directly to the infinite-dimensional polydisc $\D^\infty$ without invoking primes yields an analogous exact even-exponent theorem for $\Teq_G$, highlighting a sharp contrast in compactness between the two models: while the boundedness set is $2\N$ in both cases, the equal-speed radial operator fails to be compact at even exponents because all coordinates share the same radial speed $1$ rather than diverging prime logarithms.

\begin{theorem}\label{thm:polydisc}
There exists $G \in H^2(\D^\infty)$ with $G(0)=0$ such that, for every $0 < p \le \infty$, the following statements are equivalent:
\begin{enumerate}
\item[(i)] the equal-speed radial Volterra operator $\Teq_G$ extends to a bounded operator on $H^p(\D^\infty)$;
\item[(ii)] $p \in 2\N$.
\end{enumerate}
Moreover, for every integer $m \ge 1$, $\Teq_G$ is bounded but not compact on $H^{2m}(\D^\infty)$.
\end{theorem}

In Section~\ref{sec:interpolation}, we also record how the finite radial Volterra models of Proposition~\ref{prop:finite-model} directly witness the divergence of finite-polydisc interpolation constants as $\nu \to \infty$ (Proposition~\ref{prop:finite-polydisc-interp}). All results of this paper have been formalized in Lean~4; see the section \emph{Formal verification} at the end of the paper for the precise scope.

\subsection*{Overview of the proof}

The central difficulty in proving Theorem~\ref{thm:main} is to build finite homogeneous pairs $(F, G)$ on $\D^\nu$ for which the $L^p$ ratio $\|\Teq_G F\|_p / \|F\|_p$ (and the weighted area ratio) is arbitrarily large on a prescribed non-even interval $K \subset (2m, 2m+2)$, while simultaneously keeping the \emph{full} Hilbert-space operator norm $\|\Teq_G\|_{H^2(\D^\nu) \to H^2(\D^\nu)}$ uniformly bounded on all of $H^2(\D^\nu)$---not merely on the test function $F$. Controlling the full $H^2$ operator norm is essential both to transfer the bound to all of $\Hp^2$ and to pass automatically to $\Hp^{2m}$ via the chain rule.

Our construction proceeds in four stages. In Section~\ref{sec:laguerre}, we build a positive weight $\psi(z) = 1 - \delta P_\ell(|S_d(z)|^2)$ on $\T^d$ from the normalized linear form $S_d$ and the monic Laguerre polynomial $P_\ell$ of degree $\ell = m+2$. Because the Laguerre moment integral is nonnegative at every integer parameter yet strictly negative on $(m, m+1)$, comparison with the complex Gaussian measure on $\C^d$ yields a degree-dependent $H^2$ upper bound for $\psi$ on all homogeneous polynomials, while the central limit theorem produces a uniform $L^p$ gain against $|S_d|^p$ on compact subsets of $(2m, 2m+2)$.

In Section~\ref{sec:finite-model}, we tensor independent copies of $\psi$, write the resulting product weight as a sum of squared moduli of homogeneous analytic polynomials, and assemble a single homogeneous symbol $G$ using auxiliary variables whose exponent matches the Volterra degree damping in \eqref{eq:Teq-hom}. This balances the degree-dependent $H^2$ error against the Volterra denominator across all input bidegrees, yielding $\|\Teq_G\|_{H^2 \to H^2} \le 2$ while amplifying both the area and $L^p$ ratios arbitrarily.

In Section~\ref{sec:transfer}, we transfer $(F, G)$ to Dirichlet polynomials $(f_0, g_0)$ supported on prescribed primes via a prime-power substitution that equalizes the logarithmic speeds up to a factor in $[1, 2]$. Decomposing $\Hp^2$ into orthogonal residue-class blocks shows that $T_{g_0}$ acts on each block as $\Teq_G$ followed by a diagonal contraction, preserving the full $\Hp^2$ norm bound without loss, while a reflected Poisson inequality and a radial Bernstein estimate retain the area and output norm lower bounds for every $0 < p < \infty$.

Finally, in Section~\ref{sec:proof-main}, we sum blocks supported on pairwise disjoint prime subsets of $\mathcal{P}_0$ in $\Hp^2$ operator norm. A self-contained chain-rule identity (Lemma~\ref{lem:chain-rule}) transfers norm convergence and compactness from $\Hp^2$ to every $\Hp^{2m}$, while contractive coordinate projections and conditional Jensen's inequality extract the diverging lower bounds at every $p \notin 2\N$. Section~\ref{sec:interpolation} deduces Corollary~\ref{cor:interpolation} and Theorem~\ref{thm:polydisc}, and concludes with remarks and an open problem.

\medskip
\noindent\emph{Notation.} Throughout, $\N = \{1, 2, \dots\}$ and $\Z_{\ge 0} = \{0, 1, 2, \dots\}$. For a multi-index $\alpha = (\alpha_1, \dots, \alpha_\nu) \in \Z_{\ge 0}^\nu$, we write $|\alpha| := \sum_{i=1}^\nu \alpha_i$, $\alpha! := \prod_{i=1}^\nu \alpha_i!$, and $z^\alpha := \prod_{i=1}^\nu z_i^{\alpha_i}$. For a coordinate set $E$, $m_E$ denotes normalized Haar measure on $\T^E$, and we write $m_\nu$ on $\T^\nu$. For a finite polydisc $\D^\nu$, $\|\cdot\|_p$ denotes the $L^p(\T^\nu, m_\nu)$ norm (or quasi-norm for $0 < p < 1$).

\section{Preliminaries}\label{sec:prelim}

Let $\Pset$ be the set of prime numbers. Every integer $n \in \N$ factors uniquely as $n = \prod_{r \in \Pset} r^{\alpha_r(n)}$, where $\alpha(n) = (\alpha_r(n))_{r \in \Pset}$ has finitely many nonzero entries in $\Z_{\ge 0}$; we also write $v_r(n) := \alpha_r(n)$. Identify the infinite torus $\T^\Pset$ (also written $\T^\infty$) with the group of completely multiplicative unimodular characters $\chi$ on $\N$ via $\chi(n) = \prod_{r \in \Pset} \chi_r^{\alpha_r(n)}$.

The Bohr lift of a Dirichlet polynomial $f(s) = \sum_n a_n n^{-s}$ is the analytic trigonometric polynomial
\[
\mathcal{B}f(z) := \sum_n a_n z^{\alpha(n)}, \qquad z \in \T^\Pset.
\]
For $0 < p < \infty$, the Hardy space $\Hp^p$ of Dirichlet series is the completion of the Dirichlet polynomials with respect to the (quasi-)norm
\[
\|f\|_{\Hp^p} := \left( \int_{\T^\Pset} |\mathcal{B}f(z)|^p\,dm_\Pset(z) \right)^{1/p}.
\]
The Bohr lift extends to an isometric isomorphism from $\Hp^p$ onto the analytic Hardy space $H^p(\T^\Pset)$ \cite{Bayart2002, BondarenkoBrevigSaksmanSeip2019, HedenmalmLindqvistSeip1997, QueffelecQueffelec2020}. For $p = \infty$, we identify $\Hp^\infty$ via the Bohr lift with $H^\infty(\T^\Pset) := H^2(\T^\Pset) \cap L^\infty(\T^\Pset)$, equipped with the boundary essential supremum norm $\|f\|_{\Hp^\infty} := \|\mathcal{B}f\|_{L^\infty(\T^\Pset)}$. In particular, $\|f\|_{\Hp^2}^2 = \sum_{n \ge 1} |a_n|^2$, and since $m_\Pset$ is a probability measure, $\|f\|_{\Hp^p} \le \|f\|_{\Hp^q}$ whenever $0 < p \le q \le \infty$. Writing $f(+\infty) := a_1$, we set $\Hp_0^p := \{f \in \Hp^p : f(+\infty) = 0\}$. For $\mathcal{P}_0 \subseteq \Pset$, the subspace $\Hp^p(\mathcal{P}_0)$ is isometrically isomorphic via $\mathcal{B}$ to $H^p(\T^{\mathcal{P}_0}) \subseteq L^p(\T^{\mathcal{P}_0}, m_{\mathcal{P}_0})$. Likewise, for $0 < p < \infty$ we identify $H^p(\D^\infty)$ with the closure $H^p(\T^\N)$ in $L^p(\T^\N, m_\N)$ of analytic polynomials in finitely many variables $z = (z_1, z_2, \dots)$, and set $H^\infty(\D^\infty) := H^2(\T^\N) \cap L^\infty(\T^\N)$ equipped with $\|\cdot\|_{L^\infty(\T^\N)}$; for $G \in H^2(\D^\infty)$, $G(0)$ denotes its constant term.

Given $f(s) = \sum_{n \ge 1} a_n n^{-s} \in \Hp^p$ and $\chi \in \T^\Pset$, its vertical limit function is $f_\chi(s) := \sum_{n \ge 1} a_n \chi(n) n^{-s}$, which extends analytically to $\C_0$ for $m_\Pset$-almost every $\chi \in \T^\Pset$ \cite[Theorem 5]{Bayart2002}. For $g(s) = \sum_{n \ge 2} b_n n^{-s} \in \Hp_0^2$, the Cauchy--Schwarz inequality ensures that $g$ and $g'$ converge absolutely on $\C_{1/2}$. Hence \eqref{eq:Tg-def} is well defined on Dirichlet polynomials, and termwise integration along $w = s + \sigma$ ($\sigma \ge 0$) yields
\begin{equation}\label{eq:Tg-coeff}
T_g(k^{-s}) = \sum_{n \ge 2} b_n \frac{\log n}{\log(kn)} (kn)^{-s}, \qquad k \ge 1.
\end{equation}
More generally, for a Dirichlet polynomial $f(s) = \sum_{k \ge 1} a_k k^{-s}$, the coefficient of $T_g f$ at $N^{-s}$ ($N \ge 2$) is
\begin{equation}\label{eq:Tg-conv}
(T_g f)_N = \frac{1}{\log N} \sum_{\substack{m \mid N \\ m \ge 2}} b_m a_{N/m} \log m.
\end{equation}
In particular, $T_g 1 = g$. We say that $T_g$ is bounded (respectively, compact) on $\Hp^p$ if $T_g$, initially defined on Dirichlet polynomials, extends to a bounded (respectively, compact) linear operator from $\Hp^p$ into $\Hp^p$.

For $g \in \Hp_0^2$ and any fixed $\sigma > 0$, the twisted derivative $g'_\chi(\sigma)$ belongs to $L^2(\T^\Pset, m_\Pset)$ and has Fourier coefficients $-b_n (\log n) n^{-\sigma}$ at the characters $\chi(n)$. Indeed, for any compact $K \subset \C_0$ and bounded open neighborhood $U$ of $K$ with $\overline{U} \subset \C_0$, the submean inequality and Parseval's identity give
\[
\int_{\T^\Pset} \sup_{s \in K} |P_\chi(s)|^2\,dm_\Pset(\chi) \le C_{K,U} \int_U \int_{\T^\Pset} |P_\chi(s)|^2\,dm_\Pset(\chi)\,dA(s) \le C'_{K,U} \|P\|_{\Hp^2}^2
\]
for every Dirichlet polynomial $P$, where $A$ denotes planar Lebesgue measure. Choosing truncations of $g$ with summable successive $\Hp^2$ differences gives locally uniform convergence on $\C_0$ for $m_\Pset$-almost every $\chi$; differentiating at fixed $\sigma > 0$ and identifying limits in measure confirms that the Fourier series of $g'_\chi(\sigma)$ in $L^2(m_\Pset)$ is $-\sum_{n \ge 2} b_n (\log n) n^{-\sigma} \chi(n)$.

On a finite polydisc $\D^\nu$, given a homogeneous analytic polynomial $G$ of degree $q > 0$, we define the \emph{equal-speed radial Volterra operator} $\Teq_G$ on analytic polynomials $U$ by
\begin{equation}\label{eq:Teq-def}
\Teq_G U(z) := -\int_0^\infty U(e^{-\sigma} z) \frac{d}{d\sigma} G(e^{-\sigma} z)\,d\sigma, \qquad z \in \D^\nu.
\end{equation}
If $U$ is homogeneous of degree $k \ge 0$, then $U(e^{-\sigma} z) = e^{-k\sigma} U(z)$ and $G(e^{-\sigma} z) = e^{-q\sigma} G(z)$, so \eqref{eq:Teq-def} evaluates to
\begin{equation}\label{eq:Teq-hom}
\Teq_G U = \frac{q}{q+k} G U.
\end{equation}
More generally, for an arbitrary symbol $G(z) = \sum_\beta b_\beta z^\beta \in H^2(\D^\nu)$ or $H^2(\D^\infty)$ (where in infinite dimension all multi-indices have finite support) and an analytic polynomial $U(z) = \sum_\alpha u_\alpha z^\alpha$, we define $\Teq_G U$ by setting its constant term to $0$ and, for $\gamma \neq 0$,
\begin{equation}\label{eq:Teq-coeff}
(\Teq_G U)_\gamma := \frac{1}{|\gamma|} \sum_{0 \neq \beta \le \gamma} |\beta|\, b_\beta u_{\gamma - \beta},
\end{equation}
where $\beta \le \gamma$ is understood coordinatewise. For a monomial input $U = z^\alpha$, \eqref{eq:Teq-coeff} multiplies each nonconstant coefficient $b_\beta$ of $G$ by $\frac{|\beta|}{|\beta|+|\alpha|} \in (0, 1]$ and shifts it to $\beta + \alpha$, so $\Teq_G(z^\alpha) \in H^2$ with $\|\Teq_G(z^\alpha)\|_2 \le \|G\|_2$. By linearity, $\Teq_G U \in H^2$ for every analytic polynomial $U$, and for fixed $U$ and any $G, G' \in H^2$,
\begin{equation}\label{eq:Teq-cont}
\|\Teq_G U - \Teq_{G'} U\|_2 \le \left( \sum_\alpha |u_\alpha| \right) \|G - G'\|_2.
\end{equation}
In particular, $\Teq_G 1 = G - G(0)$. When $G$ is a finite-variable homogeneous polynomial of degree $q > 0$, \eqref{eq:Teq-coeff} agrees with \eqref{eq:Teq-def}--\eqref{eq:Teq-hom}, and Parseval's identity gives $\|\Teq_G U\|_2 \le \|GU\|_2 \le \|G\|_\infty \|U\|_2$, so $\Teq_G$ always extends to a bounded operator on $H^2(\D^\nu)$.

For a finite subset $\mathcal{Q} \subset \Pset$, define the coordinate projection $P_{\mathcal{Q}}$ on Dirichlet polynomials by
\[
P_{\mathcal{Q}}\left(\sum_n a_n n^{-s}\right) := \sum_{p \mid n \implies p \in \mathcal{Q}} a_n n^{-s}.
\]
The next lemma records the contractivity of $P_{\mathcal{Q}}$ for all $0 < p < \infty$ (cf.\ \cite[Theorem 2.1]{BondarenkoBrevigSaksmanSeip2019}).

\begin{lemma}\label{lem:proj}
Let $\mathcal{Q} \subset \Pset$ be finite and let $0 < p < \infty$. Then $P_{\mathcal{Q}}$ extends to a contractive linear projection on $\Hp^p$:
\[
\|P_{\mathcal{Q}} h\|_{\Hp^p} \le \|h\|_{\Hp^p} \qquad (h \in \Hp^p).
\]
\end{lemma}

\begin{proof}
For a Dirichlet polynomial $h$, $\mathcal{B}(P_{\mathcal{Q}} h)$ is obtained from the analytic polynomial $\mathcal{B}h$ by setting all coordinates outside $\mathcal{Q}$ to $0$. Since $\lambda \mapsto |\Phi(z_1, \dots, \lambda, \dots, z_M)|^p$ is subharmonic on $\D$ for every $0 < p < \infty$, iterating the mean-value inequality over each omitted coordinate yields $\|P_{\mathcal{Q}} h\|_{\Hp^p} \le \|h\|_{\Hp^p}$, and the result follows by density.
\end{proof}

By the Bohr lift and relabeling of coordinates, the finite-coordinate
projection $P_E$, obtained by setting the variables outside $E$ to
zero, is likewise contractive on $H^p(\D^\infty)$ for $0<p<\infty$.
On their respective boundary tori, $P_{\mathcal Q}$ and $P_E$ are the
restrictions to the analytic subspaces of the conditional expectations onto
the retained coordinates; in particular, they are contractive on $L^\infty$
and restrict to contractive projections on $\Hp^\infty$ and
$H^\infty(\D^\infty)$, respectively.

We now record a self-contained chain-rule lemma that transfers operator-norm bounds and compactness from $\Hp^p$ to $\Hp^{mp}$ (and likewise for $\Teq_G$ on $H^{mp}(\D^\nu)$) without appealing to Carleson embedding theorems.

\begin{lemma}\label{lem:chain-rule}
Let $m \ge 1$ be an integer. Then the following assertions hold:
\begin{enumerate}
\item[(i)] For any Dirichlet polynomial $h \in \Hp_0^2$ and any $0 < p < \infty$,
\begin{equation}\label{eq:chain-norm}
\|T_h\|_{\Hp^{mp} \to \Hp^{mp}} \le m \|T_h\|_{\Hp^p \to \Hp^p}.
\end{equation}
The same inequality holds for the equal-speed radial Volterra operator $\Teq_G$ on $H^p(\D^\nu)$ for any analytic polynomial symbol $G$ on $\D^\nu$:
\begin{equation}\label{eq:chain-norm-eq}
\|\Teq_G\|_{H^{mp}(\D^\nu) \to H^{mp}(\D^\nu)} \le m \|\Teq_G\|_{H^p(\D^\nu) \to H^p(\D^\nu)}.
\end{equation}
\item[(ii)] Suppose $g \in \Hp_0^2$ is a Dirichlet series for which there exist Dirichlet polynomials $h_N \in \Hp_0^2$ such that $T_{h_N} \to T_g$ in operator norm in $\B(\Hp^2)$. Then $T_{h_N} \to T_g$ in operator norm in $\B(\Hp^{2m})$, with $\|T_g\|_{\Hp^{2m} \to \Hp^{2m}} \le m \|T_g\|_{\Hp^2 \to \Hp^2}$, and $T_g$ is compact on $\Hp^{2m}$.
\end{enumerate}
\end{lemma}

\begin{proof}
(i) For $m=1$ the claim is trivial; assume $m \ge 2$. Let $f$ be a Dirichlet polynomial and set $u := T_h f$. By \eqref{eq:Tg-def}, $u' = f h'$ and $u(+\infty) = 0$. Since both sides of
\begin{equation}\label{eq:chain-id}
u^m = m T_h(f u^{m-1})
\end{equation}
have derivative $m u^{m-1} f h'$ and vanish at $+\infty$, \eqref{eq:chain-id} holds identically. Applying H\"older's inequality on $\T^\Pset$ with exponents $m$ and $m/(m-1)$ (which holds for every $p > 0$ since $\frac{1}{mp} + \frac{m-1}{mp} = \frac{1}{p}$) gives
\[
\|u\|_{\Hp^{mp}}^m = \|u^m\|_{\Hp^p} = m \|T_h(f u^{m-1})\|_{\Hp^p} \le m \|T_h\|_{\Hp^p \to \Hp^p} \|f\|_{\Hp^{mp}} \|u\|_{\Hp^{mp}}^{m-1}.
\]
Cancelling $\|u\|_{\Hp^{mp}}^{m-1}$ (if nonzero) and passing to the completion yields \eqref{eq:chain-norm}.

For $\Teq_G$ on $\D^\nu$, let $U$ be an analytic polynomial and set $u := \Teq_G U$. Then $u(0) = 0$ and $\frac{d}{d\sigma} u(e^{-\sigma} z) = U(e^{-\sigma} z) \frac{d}{d\sigma} G(e^{-\sigma} z)$, so $\frac{d}{d\sigma}(u(e^{-\sigma} z)^m) = m u(e^{-\sigma} z)^{m-1} U(e^{-\sigma} z) \frac{d}{d\sigma} G(e^{-\sigma} z)$. Integrating over $\sigma \in (0,\infty)$ yields $u^m = m \Teq_G(U u^{m-1})$, and the same H\"older estimate gives \eqref{eq:chain-norm-eq}.

(ii) Applying \eqref{eq:chain-norm} at $p=2$ to the differences $h_N - h_M$ shows that $\{T_{h_N}\}$ is Cauchy in $\B(\Hp^{2m})$, and its operator-norm limit agrees with $T_g$ on Dirichlet polynomials by the continuous inclusion $\Hp^{2m} \hookrightarrow \Hp^2$; passing to the limit in $\|T_{h_N}\|_{\Hp^{2m} \to \Hp^{2m}} \le m \|T_{h_N}\|_{\Hp^2 \to \Hp^2}$ gives $\|T_g\|_{\Hp^{2m} \to \Hp^{2m}} \le m \|T_g\|_{\Hp^2 \to \Hp^2}$. For any Dirichlet polynomial $f$, passing to the limit $N \to \infty$ in \eqref{eq:chain-id} (with $h = h_N$) via H\"older's inequality extends \eqref{eq:chain-id} to $h = g$, and density extends $u^m = m T_g(f u^{m-1})$ to every $f \in \Hp^{2m}$ with $u = T_g f$.

Since each $h_N$ is a finite linear combination of monomials $k^{-s}$ ($k \ge 2$), and by \eqref{eq:Tg-coeff} each $T_{k^{-s}}$ is the composition of an isometric shift with a compact diagonal operator on $\Hp^2$, every $T_{h_N}$ is compact on $\Hp^2$ and hence so is their norm limit $T_g$. For $m \ge 2$, let $(f_j)$ be a bounded sequence in $\Hp^{2m}$. By the inclusion $\Hp^{2m} \hookrightarrow \Hp^2$, the Dirichlet coefficients of $(f_j)$ are bounded at every index; pass to a subsequence along which every coefficient converges. For $F_{jk} := f_j - f_k$ and $U_{jk} := T_g F_{jk}$, H\"older's inequality gives a uniform $\Hp^2$ bound on $F_{jk} U_{jk}^{m-1}$, while each Dirichlet coefficient of $F_{jk} U_{jk}^{m-1}$ is a finite convolution of coefficients of $F_{jk}$ (which tend to $0$) and coefficients of $U_{jk}$ (which are uniformly bounded), hence tends to $0$ as $j, k \to \infty$. Thus $F_{jk} U_{jk}^{m-1} \to 0$ weakly in $\Hp^2$. Compactness of $T_g$ on $\Hp^2$ and \eqref{eq:chain-id} then give
\[
\|U_{jk}\|_{\Hp^{2m}}^m = m \|T_g(F_{jk} U_{jk}^{m-1})\|_{\Hp^2} \longrightarrow 0 \qquad (j, k \to \infty).
\]
Hence $(T_g f_j)$ is Cauchy in $\Hp^{2m}$, proving that $T_g$ is compact on $\Hp^{2m}$.
\end{proof}

\section{Laguerre Weights on the Torus}\label{sec:laguerre}

For an integer $d \ge 2$ and $z = (z_1, \dots, z_d) \in \T^d$, define the normalized linear form
\[
S_d(z) := d^{-1/2} \sum_{j=1}^d z_j.
\]
For an integer $\ell \ge 2$, let $P_\ell$ be the monic Laguerre polynomial of degree $\ell$:
\[
P_\ell(x) := (-1)^\ell e^x \frac{d^\ell}{dx^\ell}(x^\ell e^{-x}) = \sum_{j=0}^\ell c_j x^j, \qquad c_\ell = 1.
\]
For instance, $P_2(x) = x^2 - 4x + 2$ and $P_3(x) = x^3 - 9x^2 + 18x - 6$. Set
\begin{equation}\label{eq:delta-psi}
\delta = \delta_{d,\ell} := \left( 2 \sum_{j : c_j > 0} c_j d^j \right)^{-1}, \qquad
\psi(z) := 1 - \delta P_\ell(|S_d(z)|^2), \qquad
\eta_d := d^{-1/(2\ell+1)}.
\end{equation}
In particular, $\delta \asymp_\ell d^{-\ell}$ as $d \to \infty$. The exponential moment identity \eqref{eq:laguerre-moment} below yields
the falling factorial $a(a-1)\cdots(a-\ell+1)$. This polynomial is
nonnegative at every nonnegative integer $a$, which gives the Gaussian
$H^2$ quadratic-form bound, and is strictly negative throughout
$(m,m+1)$ when $\ell=m+2$. For example, if $p=3$, then $m=1$ and $\ell=3$,
and at $a=p/2=3/2$ the falling factorial equals
$(3/2)(1/2)(-1/2)=-3/8$. By the Gaussian approximation on the torus, the
weight $\psi=1-\delta P_3(|S_d|^2)$ therefore yields a strict gain
against $|S_d|^3$ for all sufficiently large $d$, as quantified in
Lemma~\ref{lem:laguerre}(iii).

\begin{lemma}\label{lem:laguerre}
Fix an integer $\ell \ge 2$, and for each integer $d \ge 2$ let $\delta = \delta_{d,\ell}$, $\eta_d$, and the weight function $\psi(z) = 1 - \delta P_\ell(|S_d(z)|^2)$ on $\T^d$ be defined as in \eqref{eq:delta-psi}. Then the following assertions hold:
\begin{enumerate}
\item[(i)] There exists a constant $M_\ell > 0$, depending only on $\ell$, such that for every $d \ge 2$, one has $\frac{1}{2} \le \psi \le 1 + M_\ell \delta$ on $\T^d$, and $\psi$ can be written on $\T^d$ as a finite sum of squared moduli of homogeneous analytic polynomials of degree $\ell$.
\item[(ii)] There exists a constant $C_\ell > 0$, depending only on $\ell$, such that for every $d \ge 2$ and every homogeneous analytic polynomial $h$ on $\D^d$ of degree $k \ge 0$,
\begin{equation}\label{eq:H2-weight}
\int_{\T^d} \psi(z) |h(z)|^2\,dm_d(z) \le \bigl(1 + C_\ell \delta (k + \ell) \eta_d\bigr) \|h\|_2^2.
\end{equation}
\item[(iii)] If $m \in \Z_{\ge 0}$, $\ell = m + 2$, and $K \subset (2m, 2m+2)$ is nonempty and compact, then there exists a constant $c_K > 0$, depending only on $K$, such that for all sufficiently large $d$,
\begin{equation}\label{eq:Lp-gain}
\int_{\T^d} |S_d(z)|^p \psi(z)^\theta\,dm_d(z) \ge (1 + c_K \delta) \int_{\T^d} |S_d(z)|^p\,dm_d(z)
\end{equation}
for all $p \in K$ and $\theta \in \{1, p/2\}$.
\end{enumerate}
\end{lemma}

\begin{proof}
We establish the three properties in turn.

\emph{Step 1. Pointwise bounds and sum-of-squares representation.}
On $\T^d$ we have $x := |S_d(z)|^2 \le d$. By the definition of $\delta$ in \eqref{eq:delta-psi},
\[
\psi = \frac{1}{2} + \delta \sum_{j : c_j > 0} c_j (d^j - x^j) + \delta \sum_{j : c_j < 0} |c_j| x^j.
\]
For $j \ge 1$, we factor
\[
d^j - x^j = (d - x) \sum_{v=0}^{j-1} d^{j-1-v} x^v, \qquad
d - x = \frac{1}{d} \sum_{1 \le a < b \le d} |z_a - z_b|^2.
\]
Since $x^v = |S_d^v|^2$, every term in the expansion of $\psi$ is a nonnegative linear combination of squared moduli of homogeneous analytic polynomials of degree at most $\ell$. Multiplying any homogeneous polynomial of degree $j < \ell$ by $z_1^{\ell - j}$ preserves its modulus on $\T^d$ and raises its degree to $\ell$. The lower bound $\psi \ge \frac{1}{2}$ follows immediately from this representation, while the upper bound $\psi \le 1 + M_\ell \delta$ follows because $P_\ell$ is monic and hence bounded below by some $-M_\ell$ on $[0,\infty)$. This proves (i).

\emph{Step 2. The weighted $H^2$ estimate.}
For any $a > -1$, Rodrigues' formula and $\ell$ integrations by parts give the Laguerre moment identity
\begin{equation}\label{eq:laguerre-moment}
\frac{1}{\Gamma(a+1)} \int_0^\infty P_\ell(x) x^a e^{-x}\,dx = a(a-1)\cdots(a-\ell+1).
\end{equation}
Indeed, each boundary term vanishes at $0$ (being $O(x^{a+1})$) and at $\infty$ (by exponential decay), leaving $a(a-1)\cdots(a-\ell+1)\int_0^\infty x^a e^{-x}\,dx$.

Let $\gamma_d$ be the standard complex Gaussian probability measure on $\C^d$ with Lebesgue density $\pi^{-d} e^{-|Z|^2}$. For any analytic polynomial $H$ on $\C^d$, unitary invariance of $\gamma_d$ allows us to rotate $S_d(Z)$ to $Z_1$ and expand the rotated polynomial in powers of $Z_1$. By angular orthogonality and \eqref{eq:laguerre-moment}, a term containing $Z_1^a$ contributes the radial factor $a!\,a(a-1)\cdots(a-\ell+1) \ge 0$ for every integer $a \ge 0$. Hence
\begin{equation}\label{eq:gauss-pos}
\int_{\C^d} P_\ell(|S_d(Z)|^2) |H(Z)|^2\,d\gamma_d(Z) \ge 0.
\end{equation}

We compare this Gaussian quadratic form with the corresponding form on $\T^d$. For each degree $k \ge 0$, let $V_k$ be the unitary map from the $k$-homogeneous subspace of $H^2(\D^d)$ onto the $k$-homogeneous subspace of $L^2(\C^d, \gamma_d)$ sending the orthonormal basis $z^\alpha$ to $Z^\alpha / \sqrt{\alpha!}$. In these bases, multiplication by $S_d$ from degree $k$ to degree $k+1$ has matrices $A_k$ and $B_k$ given for $|\beta| = k+1$ by
\[
(A_k u)_\beta = \frac{1}{\sqrt{d}} \sum_{j : \beta_j > 0} u_{\beta - e_j}, \qquad
(B_k u)_\beta = \frac{1}{\sqrt{d}} \sum_{j : \beta_j > 0} \sqrt{\beta_j}\, u_{\beta - e_j},
\]
where $e_j$ is the $j$-th standard unit vector. Each row of $A_k$ has at most $k+1$ nonzero entries and each input index $\alpha$ appears $d$ times across all rows, so Cauchy--Schwarz gives $\|A_k\| \le \sqrt{k+1}$. Rotating $S_d$ to $Z_1$ in $L^2(\gamma_d)$ yields the same bound $\|B_k\| \le \sqrt{k+1}$. Moreover, applying Cauchy--Schwarz in each row of $A_k - B_k$ and using $(\sqrt{t+1}-1)^2 \le t$ for all $t \ge 0$ gives
\[
\|(A_k - B_k)u\|_2^2 \le \frac{k+1}{d} \sum_{|\alpha|=k} |u_\alpha|^2 \sum_{j=1}^d (\sqrt{\alpha_j + 1} - 1)^2 \le \frac{k(k+1)}{d} \|u\|_2^2.
\]
For $1 \le j \le \ell$, telescoping the product of $j$ matrices starting at degree $k$ shows that both products have norm at most $(k+\ell)^{j/2}$, and their difference has norm at most $j (k+\ell)^{(j+1)/2} d^{-1/2}$. Comparing squared norms and summing with the coefficients of $P_\ell$, we obtain for every homogeneous analytic polynomial $h$ of degree $k$:
\[
\left| \int_{\T^d} P_\ell(|S_d(z)|^2) |h(z)|^2\,dm_d(z) - \int_{\C^d} P_\ell(|S_d(Z)|^2) |V_k h(Z)|^2\,d\gamma_d(Z) \right| \le C_\ell' (k+\ell)^{\ell + 1/2} d^{-1/2} \|h\|_2^2.
\]
By \eqref{eq:gauss-pos} and the pointwise bound $P_\ell \ge -M_\ell$, the negative part of the torus integral is bounded by $\|h\|_2^2 \min\{M_\ell, C_\ell' ((k+\ell)\eta_d)^{\ell+1/2}\}$, since $d^{-1/2} = \eta_d^{\ell+1/2}$. Using $\min\{M_\ell, C_\ell' t^{\ell+1/2}\} \le C_\ell t$ for all $t \ge 0$ yields \eqref{eq:H2-weight}.

\emph{Step 3. The uniform $L^p$ gain.}
Under $m_d$, the complex central limit theorem implies that $|S_d|^2$ converges in distribution as $d \to \infty$ to an exponential random variable of mean $1$. By orthogonality of monomials on $\T^d$ and the multinomial theorem, for every integer $N \ge 1$,
\[
\int_{\T^d} |S_d(z)|^{2N}\,dm_d(z) = d^{-N} \sum_{|\alpha|=N} \binom{N}{\alpha}^2 \le N!\, d^{-N} \sum_{|\alpha|=N} \binom{N}{\alpha} = N!.
\]
These uniform moment bounds control the tails uniformly for $p \in K$, while on any bounded interval of $x$ the functions $(x,p) \mapsto x^{p/2}$ and $(x,p) \mapsto x^{p/2} P_\ell(x)$ are uniformly continuous on $[0, R] \times K$. Covering $K$ by a finite net and applying weak convergence shows that $\int_{\T^d} |S_d|^p\,dm_d \to \Gamma(1+p/2)$ (which is bounded away from $0$ on $K$) and, by \eqref{eq:laguerre-moment},
\[
\frac{\int_{\T^d} |S_d(z)|^p P_\ell(|S_d(z)|^2)\,dm_d(z)}{\int_{\T^d} |S_d(z)|^p\,dm_d(z)} \longrightarrow \frac{p}{2}\left(\frac{p}{2}-1\right)\cdots\left(\frac{p}{2}-\ell+1\right)
\]
uniformly for $p \in K$ as $d \to \infty$. When $\ell = m + 2$ and $p \in K \subset (2m, 2m+2)$, precisely the last factor $\frac{p}{2} - m - 1$ is negative, so the limit has a strictly negative maximum on $K$. This establishes \eqref{eq:Lp-gain} for $\theta = 1$.

For $\theta = p/2$, set $u_{d,p} := |S_d|^p / \|S_d\|_p^p$. Choosing an integer $N > \sup_{p \in K} p/2 + 2\ell$ in the moment bound above gives $\int_{\T^d} u_{d,p} P_\ell(|S_d|^2)^2\,dm_d = O_K(1)$ uniformly in $d$ and $p \in K$. Applying Taylor's theorem to $s \mapsto s^{p/2}$ on $[\frac{1}{2}, 1+M_\ell \delta]$ yields
\[
\int_{\T^d} u_{d,p} \psi^{p/2}\,dm_d = 1 - \frac{p\delta}{2} \int_{\T^d} u_{d,p} P_\ell(|S_d|^2)\,dm_d + O_K(\delta^2)
\]
uniformly on $K$. Since $\inf K > 0$ and $\delta \to 0$, \eqref{eq:Lp-gain} follows for $\theta = p/2$ as well (after decreasing $c_K$ if necessary).
\end{proof}

\begin{remark}[Bargmann--Fock interpretation]\label{rem:commutator}
From an operator-theoretic viewpoint, \eqref{eq:gauss-pos} reflects Wick normal ordering on the analytic Bargmann--Fock space $\mathcal{F}^2(\C^d) \subset L^2(\C^d, \gamma_d)$. On the dense domain of analytic polynomials in $\mathcal{F}^2(\C^d)$, multiplication by $S_d$ (denoted $B$) and its $\mathcal{F}^2(\C^d)$-adjoint $B^*$ (directional differentiation along $S_d$) satisfy $[B^*, B] = I$, and the quadratic form of $P_\ell(|S_d|^2)$ on $\mathcal{F}^2(\C^d)$ coincides with the nonnegative normal-ordered operator $B^\ell (B^*)^\ell$. On the torus Hardy space $H^2(\D^d)$, the analytic shift $A := d^{-1/2}\sum_{j=1}^d S_j$ satisfies the perturbed relation $A^* A - A A^* = I - E$, where $E := d^{-1}\sum_{j=1}^d S_j S_j^*$ obeys $0 \le E \le \min(k/d, 1) I$ on $k$-homogeneous polynomials.
\end{remark}

\section{Finite Homogeneous Models on Polydiscs}\label{sec:finite-model}

We now amplify the local gain of Lemma~\ref{lem:laguerre} by tensoring independent copies and passing to a scalar homogeneous symbol on a finite polydisc.

\begin{proposition}\label{prop:finite-model}
Let $m \in \Z_{\ge 0}$, put $\ell := m + 2$, and fix a nonempty compact set $K \subset (2m, 2m+2)$. For every $A > 0$, there exist an integer $\nu \ge 1$ and nonzero homogeneous analytic polynomials $F, G$ on $\D^\nu$, of degrees $r$ and $q = 2\ell r$ respectively, such that
\begin{equation}\label{eq:finite-model}
\|\Teq_G\|_{H^2(\D^\nu) \to H^2(\D^\nu)} \le 2, \qquad
\frac{\int_{\T^\nu} |F|^p |G|^2\,dm_\nu}{\|F\|_p^p} \ge A, \qquad
\frac{\|F G\|_p}{\|F\|_p} \ge A
\end{equation}
simultaneously for all $p \in K$.
\end{proposition}

\begin{proof}
Let $r \in \N$ and $d \ge 2$ be parameters to be chosen below. Take $r$ independent copies $z^{(1)}, \dots, z^{(r)} \in \D^d$ of the variables in Lemma~\ref{lem:laguerre}, collect them in $z = (z^{(1)}, \dots, z^{(r)}) \in \D^{rd}$, and define
\[
F(z) := \prod_{a=1}^r S_d(z^{(a)}), \qquad W(z) := \prod_{a=1}^r \psi(z^{(a)}).
\]
Then $F$ is homogeneous of degree $r$. By Lemma~\ref{lem:laguerre}(i), tensoring the sum-of-squares representations of $\psi$ gives $W(z) = \sum_{j=1}^J |h_j(z)|^2$ on $\T^{rd}$, where each $h_j$ is a homogeneous analytic polynomial of degree $L := \ell r$. Introduce $J$ auxiliary variables $w = (w_1, \dots, w_J) \in \D^J$, set $\nu := rd + J$, and define
\[
G(z, w) := \sum_{j=1}^J h_j(z) w_j^L,
\]
viewing $F(z,w) := F(z)$ on $\D^\nu$. Then $G$ has bidegree $(L, L)$ in $(z, w)$ and total degree $q := 2L = 2\ell r$. The choice of auxiliary exponent $L$ (making $q = 2L$) is tailored to the full $H^2$ estimate in Step~2 below: on inputs of auxiliary degree $b$, each output monomial $w^\gamma$ receives contributions from at most $1 + b/L$ summands of $G$, and setting $q = 2L$ allows this overlap factor to be absorbed into the Volterra degree damping $q^2/(q+k+b)^2$ via the algebraic identity $(q+k+b)^2 = (q+2k)(q+2b) + (k-b)^2$.

\emph{Step 1. Lower bounds on $K$.}
For each fixed $z \in \T^{rd}$, orthogonality of the monomials $w_j^L$ on $\T^J$ yields $\int_{\T^J} |G(z,w)|^2\,dm_J(w) = W(z)$. Integrating over $\T^{rd}$ and applying Lemma~\ref{lem:laguerre}(iii) with $\theta = 1$ gives, for all sufficiently large $d$ and every $p \in K$,
\begin{equation}\label{eq:area-gain}
\frac{\int_{\T^\nu} |F|^p |G|^2\,dm_\nu}{\|F\|_p^p} = \left( \frac{\int_{\T^d} |S_d|^p \psi\,dm_d}{\int_{\T^d} |S_d|^p\,dm_d} \right)^r \ge (1 + c_K \delta)^r.
\end{equation}

For the $L^p$ norm of $FG$, observe that the monomials $w_j^{2L}$ and $w_i^L w_j^L$ ($1 \le i < j \le J$) in $G(z,w)^2$ are pairwise orthogonal on $\T^J$, so Parseval's identity gives
\[
\int_{\T^J} |G(z,w)|^4\,dm_J(w) = \sum_{j=1}^J |h_j(z)|^4 + 4 \sum_{1 \le i < j \le J} |h_i(z) h_j(z)|^2 = 2 W(z)^2 - \sum_{j=1}^J |h_j(z)|^4 \le 2 W(z)^2.
\]
Let $E_z := \{w \in \T^J : |G(z,w)|^2 \ge W(z)/2\}$. Splitting $\int_{\T^J} |G|^2\,dm_J$ over $E_z$ and its complement and applying Cauchy--Schwarz gives $W(z) \le \frac{1}{2} W(z) + \sqrt{2}\, W(z)\, m_J(E_z)^{1/2}$, whence $m_J(E_z) \ge \frac{1}{8}$. Consequently,
\[
\int_{\T^J} |G(z,w)|^p\,dm_J(w) \ge \frac{2^{-p/2}}{8} W(z)^{p/2}.
\]
Integrating over $\T^{rd}$ and invoking Lemma~\ref{lem:laguerre}(iii) with $\theta = p/2$ yields
\begin{equation}\label{eq:product-gain}
\frac{\|F G\|_p^p}{\|F\|_p^p} \ge \frac{2^{-p/2}}{8} \left( \frac{\int_{\T^d} |S_d|^p \psi^{p/2}\,dm_d}{\int_{\T^d} |S_d|^p\,dm_d} \right)^r \ge \frac{2^{-p/2}}{8} (1 + c_K \delta)^r \qquad (p \in K).
\end{equation}

\emph{Step 2. The full $H^2(\D^\nu)$ operator-norm bound.}
Let $H(z)$ be an analytic polynomial of total degree at most $k$ in the main variables $z$. Since $\psi(z^{(a)})$ depends only on $|S_d(z^{(a)})|^2$, rotating all coordinates of any single block $z^{(a)}$ by $e^{i\phi}$ leaves both $W$ and $m_{rd}$ invariant. Hence components of $H$ with distinct block multi-degrees $(k_1, \dots, k_r)$ are mutually orthogonal in both $L^2(\T^{rd}, W\,dm_{rd})$ and $L^2(\T^{rd}, dm_{rd})$. Applying \eqref{eq:H2-weight} successively to each block $a = 1, \dots, r$ via Fubini's theorem and combining with the pointwise bound $W \le (1 + M_\ell \delta)^r \le e^{M_\ell \delta r}$ gives
\begin{equation}\label{eq:Ud-bound}
\int_{\T^{rd}} W(z) |H(z)|^2\,dm_{rd}(z) \le U_d(k) \|H\|_2^2, \qquad U_d(k) := \min\bigl\{ e^{C_\ell \delta (k + \ell r) \eta_d},\; e^{M_\ell \delta r} \bigr\}.
\end{equation}

Now consider an analytic polynomial $U(z, w) = \sum_{|\alpha|=b} U_\alpha(z) w^\alpha$ of bidegree $(k, b)$ in $(z, w)$. In the expansion $G U = \sum_{|\gamma| = b + L} (GU)_\gamma(z) w^\gamma$, we have
\[
(GU)_\gamma(z) = \sum_{j : \gamma_j \ge L} h_j(z) U_{\gamma - L e_j}(z).
\]
Since $\sum_{j=1}^J \gamma_j = b + L$, at most $\lfloor (b+L)/L \rfloor \le 1 + b/L$ indices satisfy $\gamma_j \ge L$. By Cauchy--Schwarz,
\[
|(GU)_\gamma(z)|^2 \le \left(1 + \frac{b}{L}\right) \sum_{j : \gamma_j \ge L} |h_j(z)|^2 |U_{\gamma - L e_j}(z)|^2.
\]
Summing over $|\gamma| = b + L$ (where $\alpha = \gamma - L e_j$ bijects onto $\{|\alpha| = b\}$ for each $j$), applying Parseval's identity on $\T^J$, integrating over $\T^{rd}$, and invoking \eqref{eq:Ud-bound} for each $U_\alpha$ yields
\[
\|G U\|_2^2 \le \left(1 + \frac{b}{L}\right) U_d(k) \|U\|_2^2.
\]
By \eqref{eq:Teq-hom}, $\Teq_G U = \frac{q}{q+k+b} G U$. Since $q = 2L$, we have $q^2(1 + b/L) = q(q + 2b)$ and $(q + k + b)^2 = (q + 2k)(q + 2b) + (k - b)^2 \ge (q + 2k)(q + 2b)$, whence
\[
\|\Teq_G U\|_2^2 \le \frac{q^2(1 + b/L)}{(q+k+b)^2} U_d(k) \|U\|_2^2 \le \frac{q}{q + 2k} U_d(k) \|U\|_2^2.
\]
Since $G$ has bidegree $(L, L)$, distinct input bidegrees $(k, b)$ map to pairwise orthogonal output bidegrees $(k+L, b+L)$ in $H^2(\D^\nu)$. Summing over $(k, b)$ and passing to $H^2(\D^\nu)$ by density yields
\begin{equation}\label{eq:Teq-H2-sup}
\|\Teq_G\|_{H^2(\D^\nu) \to H^2(\D^\nu)}^2 \le \sup_{k \ge 0} \frac{q}{q + 2k} U_d(k).
\end{equation}

\emph{Step 3. Choice of parameters.}
Fix $T > 0$ so large that $e^{c_K T} > A$ and $(2^{-p/2}/8)^{1/p} e^{c_K T / p} > A$ for every $p \in K$, and set $r := \lceil T / \delta \rceil$ so that $\delta r \to T$ as $d \to \infty$. Fix $D > 0$ large enough that $\frac{\ell}{\ell + D} e^{M_\ell T} \le 2$. For $k \le D r$, the first term in $U_d(k)$ satisfies $e^{C_\ell \delta (k + \ell r) \eta_d} \le e^{C_\ell \delta r (D + \ell) \eta_d} \to 1$ as $d \to \infty$ (since $\eta_d \to 0$). For $k > D r$, using $q = 2\ell r$ gives
\[
\frac{q}{q + 2k} U_d(k) \le \frac{2\ell r}{2\ell r + 2 D r} e^{M_\ell \delta r} = \frac{\ell}{\ell + D} e^{M_\ell \delta r} \longrightarrow \frac{\ell}{\ell + D} e^{M_\ell T} \le 2.
\]
Since $q/(q+2k)\le 1$, the uniform upper bound for
$\frac{q}{q+2k}U_d(k)$ in the range $k\le Dr$ tends to $1$, while the
uniform upper bound in the range $k>Dr$ tends to a value at most $2$.
Thus the supremum on the right-hand side of \eqref{eq:Teq-H2-sup}
is at most $4$ for all sufficiently large $d$. It follows that
$\|\Teq_G\|_{H^2 \to H^2}^2\le 4$, and hence
$\|\Teq_G\|_{H^2 \to H^2}\le 2$.
Moreover, $(1+c_K\delta)^r \to e^{c_K T}$ ensures that both lower
bounds in \eqref{eq:finite-model} hold simultaneously on $K$ via
\eqref{eq:area-gain} and \eqref{eq:product-gain}.
\end{proof}

\section{Transfer Principle to Prescribed Primes}\label{sec:transfer}

We first establish two auxiliary inequalities valid for arbitrary positive frequency vectors $\lambda = (\lambda_1, \dots, \lambda_\nu) \in (0,\infty)^\nu$. For an analytic polynomial $H$ in $\nu$ variables, put
\[
H_{\lambda,\chi}(s) := H(e^{-\lambda_1 s} \chi_1, \dots, e^{-\lambda_\nu s} \chi_\nu), \qquad
B_H := \max_{\alpha \in \supp H} \lambda \cdot \alpha \qquad (\chi \in \T^\nu),
\]
where $\supp H \subset \Z_{\ge 0}^\nu$ is the set of exponents with nonzero coefficient.

\begin{lemma}\label{lem:radial-poisson}
Let $F, G$ be nonzero analytic polynomials on $\D^\nu$. For every $p > 0$ and $\sigma > 0$,
\begin{equation}\label{eq:radial-poisson}
\int_{\T^\nu} |F_{\lambda,\chi}(\sigma)|^p |G_{\lambda,\chi}(\sigma)|^2\,dm_\nu(\chi) \ge e^{-\sigma (p B_F + 2 B_G)} \int_{\T^\nu} |F(\chi)|^p |G(\chi)|^2\,dm_\nu(\chi).
\end{equation}
\end{lemma}

\begin{proof}
Fix $\chi \in \T^\nu$ and $\sigma > 0$. For $H \in \{F, G\}$, the reflected exponential polynomial $\widetilde{H}_\chi(u) := e^{-B_H u} H_{\lambda,\chi}(\sigma - u)$ is bounded and holomorphic on $\operatorname{Re} u > 0$, because its frequencies $B_H - \lambda \cdot \alpha$ are nonnegative. Therefore $|\widetilde{F}_\chi|^p |\widetilde{G}_\chi|^2$ is bounded and subharmonic on $\operatorname{Re} u > 0$ (being $\exp(p \log |\widetilde{F}_\chi| + 2 \log |\widetilde{G}_\chi|)$ with value $0$ at zeros). Evaluating the Poisson inequality at $u = \sigma$ yields
\[
e^{-\sigma(p B_F + 2 B_G)} |F(\chi)|^p |G(\chi)|^2 \le \int_\R |F_{\lambda,\chi}(\sigma - it)|^p |G_{\lambda,\chi}(\sigma - it)|^2 \frac{\sigma\,dt}{\pi(\sigma^2 + t^2)}.
\]
Integrating over $\chi \in \T^\nu$ and noting that the rotation $\chi_j \mapsto e^{i\lambda_j t} \chi_j$ preserves $m_\nu$ gives \eqref{eq:radial-poisson}.
\end{proof}

\begin{lemma}\label{lem:bernstein-radial}
For every analytic polynomial $H$ on $\D^\nu$ with $B_H > 0$ and every $p > 0$,
\begin{equation}\label{eq:bernstein-radial}
\|R_\lambda H\|_p \le 2 e\, 4^{1/p} B_H \|H\|_p, \qquad R_\lambda := \sum_{i=1}^\nu \lambda_i z_i \partial_{z_i}.
\end{equation}
\end{lemma}

\begin{proof}
For $x > 0$, applying Lemma~\ref{lem:radial-poisson} at $\sigma = x$ to $H(e^{\lambda_1 x} z_1, \dots, e^{\lambda_\nu x} z_\nu)$ and $1$ bounds the $L^p$ norm of the outward dilate by $e^{B_H x} \|H\|_p$, while inward dilates are contractions by the coordinatewise submean inequality. By Haar invariance of $m_\nu$ under rotations, for $u = x + iy \in \C$ the entire function $h_\chi(u) := H(e^{\lambda_1 u} \chi_1, \dots, e^{\lambda_\nu u} \chi_\nu)$ satisfies
\[
\int_{\T^\nu} |h_\chi(u)|^p\,dm_\nu(\chi) \le e^{p B_H \max(x, 0)} \|H\|_p^p.
\]
Set $R := B_H^{-1}$. Applying Cauchy's estimate on $|u| = R/2$ followed by the submean inequality for $|h_\chi|^p$ on discs of radius $R/2$ centered on that circle gives
\[
|h_\chi'(0)|^p \le \left(\frac{2}{R}\right)^p \frac{4}{\pi R^2} \int_{|u| < R} |h_\chi(u)|^p\,dA(u).
\]
Integrating over $\T^\nu$, noting $h_\chi'(0) = R_\lambda H(\chi)$, and using $e^{p B_H R} = e^p$ yields \eqref{eq:bernstein-radial}.
\end{proof}

We now set up the prime-power transfer. Fix distinct primes $\pi_1, \dots, \pi_\nu \in \Pset$ and a scale parameter $A > 0$. Define
\[
L_\pi := \max_{1 \le i \le \nu} \log \pi_i, \qquad
e_i := \left\lceil \frac{A}{\log \pi_i} \right\rceil, \qquad
\lambda_i := \frac{e_i \log \pi_i}{A}, \qquad
\lambda_{\max} := \max_{1 \le i \le \nu} \lambda_i.
\]
By the ceiling rule, $A \le e_i \log \pi_i < A + \log \pi_i$, so
\begin{equation}\label{eq:lambda-range}
1 \le \lambda_i \le 1 + \frac{L_\pi}{A} \qquad (1 \le i \le \nu).
\end{equation}
For $\alpha \in \Z_{\ge 0}^\nu$, write $N_\alpha := \prod_{i=1}^\nu \pi_i^{e_i \alpha_i}$, so that $\log N_\alpha = A(\lambda \cdot \alpha)$. Define the substitution map on analytic polynomials $K(z) = \sum_\alpha c_\alpha z^\alpha$ on $\D^\nu$ by
\[
(\Lambda_A K)(s) := K(\pi_1^{-e_1 s}, \dots, \pi_\nu^{-e_\nu s}) = \sum_\alpha c_\alpha N_\alpha^{-s}.
\]
Given nonzero homogeneous analytic polynomials $F$ and $G(z) = \sum_{|\beta|=q} b_\beta z^\beta$ on $\D^\nu$ with $q > 0$, define the Dirichlet polynomials
\begin{equation}\label{eq:f0-g0}
f_0 := \Lambda_A F, \qquad g_0(s) := \sum_{|\beta|=q} \frac{q b_\beta}{\lambda \cdot \beta} N_\beta^{-s},
\end{equation}
both supported on integers generated by $\{\pi_1, \dots, \pi_\nu\}$, with $g_0 \in \Hp_0^2$.

\begin{proposition}[Transfer to prescribed primes]\label{prop:transfer}
Let $F \neq 0$ and $G$ be homogeneous analytic polynomials on $\D^\nu$ of degrees $r \ge 0$ and $q > 0$, respectively. For any distinct primes $\pi_1, \dots, \pi_\nu \in \Pset$ and every $A > 0$, the pair $(f_0, g_0)$ in \eqref{eq:f0-g0} satisfies the following properties:
\begin{enumerate}
\item[(i)] $\|\Lambda_A K\|_{\Hp^p} = \|K\|_p$ for every polynomial $K$ on $\D^\nu$ and all $0 < p < \infty$; in particular, $\|f_0\|_{\Hp^p} = \|F\|_p$.
\item[(ii)] $T_{g_0}$ extends to a bounded operator on $\Hp^2$, and
\[
\|T_{g_0}\|_{\Hp^2 \to \Hp^2} \le \|\Teq_G\|_{H^2(\D^\nu) \to H^2(\D^\nu)}.
\]
\item[(iii)] For every $0 < p < \infty$, setting $f_{0,p} := f_0 / \|f_0\|_{\Hp^p}$,
\[
I_p(g_0, f_{0,p}) \ge \frac{q^2}{\lambda_{\max}^2 (pr + 2q)^2} \frac{\int_{\T^\nu} |F|^p |G|^2\,dm_\nu}{\|F\|_p^p}, \qquad
\|T_{g_0} f_{0,p}\|_{\Hp^p} \ge \frac{q}{2 e\, 4^{1/p} \lambda_{\max} (r + q)} \frac{\|FG\|_p}{\|F\|_p}.
\]
In particular, if $A = L_\pi$ (so $\lambda_{\max} \le 2$), $q = 2\ell r$ with $\ell \ge 2$, and $0 < p < 2\ell$, then
\[
I_p(g_0, f_{0,p}) \ge \frac{1}{36} \frac{\int_{\T^\nu} |F|^p |G|^2\,dm_\nu}{\|F\|_p^p}, \qquad
\|T_{g_0} f_{0,p}\|_{\Hp^p} \ge \frac{1}{5 e\, 4^{1/p}} \frac{\|FG\|_p}{\|F\|_p}.
\]
\end{enumerate}
\end{proposition}

\begin{proof}
(i) The Bohr lift of $\Lambda_A K$ is obtained from $K$ by substituting $\chi_{\pi_i}^{e_i}$ in the $i$-th variable. Integrating out all primes outside $\{\pi_1, \dots, \pi_\nu\}$ reduces the $\Hp^p$ integral to $\T^\nu$, and since each circle power map $\eta \mapsto \eta^{e_i}$ ($e_i \in \N$) preserves $m_1$, Fubini's theorem gives $\|\Lambda_A K\|_{\Hp^p} = \|K\|_p$.

(ii) Since $\log N_\beta = A(\lambda \cdot \beta)$, differentiating \eqref{eq:f0-g0} yields
\begin{equation}\label{eq:g0-deriv}
-g_0'(s) = A q \sum_{|\beta|=q} b_\beta N_\beta^{-s} = A q (\Lambda_A G)(s).
\end{equation}
Every integer $n \in \N$ factors uniquely as $n = n_* N_\alpha$, where $\alpha_i := \lfloor v_{\pi_i}(n)/e_i \rfloor$, $a_i := v_{\pi_i}(n) - e_i \alpha_i \in \{0, \dots, e_i - 1\}$, and $n_* := n_0 \prod_{i=1}^\nu \pi_i^{a_i}$ with $n_0$ coprime to every $\pi_i$. Thus $\Hp^2$ decomposes as the orthogonal direct sum
\[
\Hp^2 = \bigoplus_{n_*} \mathcal{H}_{n_*}, \qquad \mathcal{H}_{n_*} := \overline{\mathrm{span}}\{(n_* N_\alpha)^{-s} : \alpha \in \Z_{\ge 0}^\nu\}.
\]
For each allowed $n_*$, the map $U \mapsto n_*^{-s} \Lambda_A U$ is an isometry from $H^2(\D^\nu)$ onto $\mathcal{H}_{n_*}$, and each block $\mathcal{H}_{n_*}$ is invariant under $T_{g_0}$. Putting $c := (\log n_*)/A \ge 0$ and substituting \eqref{eq:g0-deriv} into \eqref{eq:Tg-def} shows that for any polynomial $U$ on $\D^\nu$,
\begin{equation}\label{eq:block-action}
T_{g_0}(n_*^{-s} \Lambda_A U) = n_*^{-s} \Lambda_A P_c, \qquad (P_c)_\gamma = \frac{q (GU)_\gamma}{\lambda \cdot \gamma + c} = \frac{|\gamma|}{\lambda \cdot \gamma + c} (\Teq_G U)_\gamma \quad (|\gamma| \ge q),
\end{equation}
with all coefficients of degree $< q$ vanishing. Since $\lambda_i \ge 1$ and $c \ge 0$, we have $0 < \frac{|\gamma|}{\lambda \cdot \gamma + c} \le 1$. Parseval's identity gives $\|T_{g_0}(n_*^{-s} \Lambda_A U)\|_{\Hp^2} = \|P_c\|_2 \le \|\Teq_G U\|_2 \le \|\Teq_G\|_{H^2 \to H^2} \|n_*^{-s} \Lambda_A U\|_{\Hp^2}$. Summing the squared norms over the mutually orthogonal blocks $\mathcal{H}_{n_*}$ yields (ii).

(iii) Put $F_p := F / \|F\|_p$. By \eqref{eq:g0-deriv}, the measure-preserving power map, and the change of variable $\rho = A\sigma$ in \eqref{eq:Ip-def} (where $A^2$ from $(g_0')^2$ cancels $A^{-2}$ from $\sigma\,d\sigma$), we have
\[
I_p(g_0, f_{0,p}) = q^2 \int_0^\infty \int_{\T^\nu} |(F_p)_{\lambda,\chi}(\rho)|^p |G_{\lambda,\chi}(\rho)|^2\,dm_\nu(\chi)\,\rho\,d\rho.
\]
Applying Lemma~\ref{lem:radial-poisson} and integrating $\int_0^\infty e^{-\rho(p B_F + 2 B_G)} \rho\,d\rho = (p B_F + 2 B_G)^{-2}$ gives
\[
I_p(g_0, f_{0,p}) \ge \frac{q^2}{(p B_F + 2 B_G)^2} \int_{\T^\nu} |F_p|^p |G|^2\,dm_\nu.
\]
Since $B_F \le \lambda_{\max} r$ and $B_G \le \lambda_{\max} q$, the first inequality in (iii) follows.

For the output norm bound, \eqref{eq:block-action} with $n_* = 1$, $c = 0$, and $U = F_p$ gives $T_{g_0} f_{0,p} = \Lambda_A Q$, where $Q$ is the homogeneous polynomial of degree $r+q$ satisfying $R_\lambda Q = q F_p G$. Since $B_Q \le \lambda_{\max} (r+q)$, Lemma~\ref{lem:bernstein-radial} and part (i) yield
\[
q \|F_p G\|_p = \|R_\lambda Q\|_p \le 2 e\, 4^{1/p} \lambda_{\max} (r+q) \|Q\|_p = 2 e\, 4^{1/p} \lambda_{\max} (r+q) \|T_{g_0} f_{0,p}\|_{\Hp^p},
\]
giving the second inequality in (iii). When $A = L_\pi$ ($\lambda_{\max} \le 2$), $q = 2\ell r$ ($\ell \ge 2$), and $p < 2\ell$, we have $p r + 2q < 3q$ and $r + q \le \frac{5}{4} q$, whence $\frac{q^2}{\lambda_{\max}^2 (pr + 2q)^2} \ge \frac{1}{36}$ and $\frac{q}{2\lambda_{\max}(r+q)} \ge \frac{1}{5}$.
\end{proof}

Combining Proposition~\ref{prop:finite-model} and Proposition~\ref{prop:transfer}(i)--(iii) with the choice $A = L_\pi$ immediately gives the single-block building step for Theorem~\ref{thm:main}.

\begin{corollary}\label{cor:block}
Let $m \in \Z_{\ge 0}$, let $K \subset (2m, 2m+2)$ be a nonempty compact interval, and let $M > 0$. For any infinite set of primes $\mathcal{P} \subseteq \Pset$, there exist a finite subset $\mathcal{Q} \subset \mathcal{P}$ and Dirichlet polynomials $f_0, g_0$ supported on integers generated by $\mathcal{Q}$, with $g_0 \in \Hp_0^2$, such that
\[
\|T_{g_0}\|_{\Hp^2 \to \Hp^2} \le 2, \qquad I_p(g_0, f_{0,p}) \ge M, \qquad \|T_{g_0} f_{0,p}\|_{\Hp^p} \ge M \qquad (p \in K),
\]
where $f_{0,p} := f_0 / \|f_0\|_{\Hp^p}$.
\end{corollary}

\begin{proof}
Put $p_- := \min K > 0$ and $A_0 := \max\{36 M,\, 5 e\, 4^{1/p_-} M\}$. Apply Proposition~\ref{prop:finite-model} with lower bound $A_0$ to obtain homogeneous polynomials $F, G$ on $\D^\nu$ of degrees $r, q = 2(m+2)r$, select $\nu$ distinct primes $\pi_1, \dots, \pi_\nu \in \mathcal{P}$ to form $\mathcal{Q}$, and apply Proposition~\ref{prop:transfer}(i)--(iii) with $A = L_\pi = \max_{1 \le i \le \nu} \log \pi_i$.
\end{proof}

\section{Proof of main results}\label{sec:proof-main}

\begin{proof}[Proof of Theorem~\ref{thm:main}]
Enumerate the compact intervals
\begin{equation}\label{eq:Kmj}
K_{m,j} := \left[2m + \frac{1}{j},\; 2m + 2 - \frac{1}{j}\right], \qquad m \in \Z_{\ge 0},\; j \ge 2,
\end{equation}
as $K_1, K_2, \dots$ in increasing order of $m + j$ (with ties broken by increasing $j$). For every fixed $p \in (0,\infty) \setminus 2\N$, setting $m := \lfloor p/2 \rfloor$ gives $p \in K_{m,j}$ for all sufficiently large $j$, so $p \in K_n$ for infinitely many $n \ge 1$.

Inductively at each stage $n \ge 1$, apply Corollary~\ref{cor:block} to the interval $K_n$, the lower bound $M = 16^n$, and the infinite set of unused primes $\mathcal{P}_0 \setminus \bigcup_{j=1}^{n-1} \mathcal{Q}_j$. We obtain pairwise disjoint finite subsets $\mathcal{Q}_n \subset \mathcal{P}_0$ and Dirichlet polynomials $f_n, g_n$ supported on integers generated by $\mathcal{Q}_n$, with $g_n \in \Hp_0^2$, such that the normalized polynomials $f_{n,p} := f_n / \|f_n\|_{\Hp^p}$ satisfy
\begin{equation}\label{eq:stage-bounds}
\|T_{g_n}\|_{\Hp^2 \to \Hp^2} \le 2, \qquad \|f_{n,p}\|_{\Hp^p} = 1, \qquad I_p(g_n, f_{n,p}) \ge 16^n, \qquad \|T_{g_n} f_{n,p}\|_{\Hp^p} \ge 4^n
\end{equation}
for every $p \in K_n$. Explicitly, if $K_n = K_{m,j}$ uses parameters $d_n, r_n$, primes $\pi_{n,a,i} \in \mathcal{Q}_n$ for the $i$-th main coordinate of group $a$ ($1 \le a \le r_n$, $1 \le i \le d_n$), and $e_{n,a,i} = \lceil A_n / \log \pi_{n,a,i} \rceil$ with $A_n = \max_{\pi \in \mathcal{Q}_n} \log \pi$, then
\begin{equation}\label{eq:fnp}
f_{n,p}(s) = D_{n,p}^{-r_n} \prod_{a=1}^{r_n} \left( d_n^{-1/2} \sum_{i=1}^{d_n} \pi_{n,a,i}^{-e_{n,a,i} s} \right), \qquad D_{n,p} := \|S_{d_n}\|_{L^p(\T^{d_n})}.
\end{equation}

Define
\begin{equation}\label{eq:g-def}
g := \sum_{n=1}^\infty 2^{-n} g_n.
\end{equation}
Since $T_{g_n} 1 = g_n$, \eqref{eq:stage-bounds} gives $\|g_n\|_{\Hp^2} \le \|T_{g_n}\|_{\Hp^2 \to \Hp^2} \le 2$, so the series \eqref{eq:g-def} converges absolutely in $\Hp_0^2 \cap \Hp^2(\mathcal{P}_0)$. Moreover,
\[
\sum_{n=1}^\infty 2^{-n} \|T_{g_n}\|_{\Hp^2 \to \Hp^2} \le 2 \sum_{n=1}^\infty 2^{-n} < \infty,
\]
so the operator series $S := \sum_{n=1}^\infty 2^{-n} T_{g_n}$ converges in operator norm in $\B(\Hp^2)$. By \eqref{eq:Tg-conv}, for every Dirichlet polynomial $f$ and every $N \ge 2$, the $N$-th coefficient $(T_g f)_N$ is a finite linear combination of coefficients of $g$, so coefficientwise convergence of \eqref{eq:g-def} implies $S f = T_g f$. Thus $S$ is a bounded extension of $T_g$ to $\Hp^2$.

\emph{Compactness and norm closure at all even exponents $p = 2m$.}
Set $h_N := \sum_{n=1}^N 2^{-n} g_n$. Since each $h_N \in \Hp_0^2$ is a Dirichlet polynomial supported on integers generated by $\mathcal{P}_0$ and $T_{h_N} = \sum_{n=1}^N 2^{-n} T_{g_n} \to T_g$ in operator norm in $\B(\Hp^2)$, Lemma~\ref{lem:chain-rule}(ii) immediately shows that for every integer $m \ge 1$, $T_{h_N} \to T_g$ in operator norm in $\B(\Hp^{2m})$ and $T_g$ is compact on $\Hp^{2m}$; in particular, $T_g$ lies in the operator-norm closure in $\B(\Hp^{2m})$ of Volterra operators with Dirichlet-polynomial symbols supported on integers generated by $\mathcal{P}_0$. This establishes part (a) and the implications (iii) $\implies$ (ii) $\implies$ (i) of Theorem~\ref{thm:main}.

\emph{Unboundedness at every non-even exponent $p \in (0,\infty) \setminus 2\N$.}
Fix $p \in (0,\infty) \setminus 2\N$ and any $n \ge 1$ such that $p \in K_n$. Let $P_{\mathcal{Q}_n}$ be the contractive coordinate projection on $\Hp^p$ from Lemma~\ref{lem:proj}. Choose a positive even integer $2a \ge p$. Since $T_g$ is bounded on $\Hp^{2a}$ and $\Hp^{2a} \hookrightarrow \Hp^p$, the series $T_g f_{n,p} = \sum_{j=1}^\infty 2^{-j} T_{g_j} f_{n,p}$ converges in $\Hp^{2a}$, and hence also in $\Hp^p$. Because $g_n$ and $f_{n,p}$ are supported on integers generated by $\mathcal{Q}_n$, so is $T_{g_n} f_{n,p}$, whence $P_{\mathcal{Q}_n} T_{g_n} f_{n,p} = T_{g_n} f_{n,p}$. On the other hand, for every $j \neq n$, each term in $g_j \in \Hp_0^2$ has a prime divisor in $\mathcal{Q}_j \subseteq \Pset \setminus \mathcal{Q}_n$, so every term in $T_{g_j} f_{n,p}$ has a prime divisor outside $\mathcal{Q}_n$, giving $P_{\mathcal{Q}_n} T_{g_j} f_{n,p} = 0$. By continuity and contractivity of $P_{\mathcal{Q}_n}$ on $\Hp^p$ together with \eqref{eq:stage-bounds},
\[
\|T_g f_{n,p}\|_{\Hp^p} \ge \|P_{\mathcal{Q}_n} T_g f_{n,p}\|_{\Hp^p} = 2^{-n} \|T_{g_n} f_{n,p}\|_{\Hp^p} \ge 2^{-n} \cdot 4^n = 2^n.
\]

For the Carleson area integral, fix $\sigma > 0$. As noted in Section~\ref{sec:prelim}, $g'_\chi(\sigma)$ lies in $L^2(\T^\Pset, m_\Pset)$ with Fourier coefficients $-b_k (\log k) k^{-\sigma}$. Viewing $P_{\mathcal{Q}_n}$ as conditional expectation onto the $\mathcal{Q}_n$ coordinates on $\T^\Pset$, the disjointness of the prime sets $\mathcal{Q}_j$ and $g_j(+\infty) = 0$ yield $P_{\mathcal{Q}_n}(g'_\chi(\sigma)) = 2^{-n} (g_n)'_\chi(\sigma)$. Since $|(f_{n,p})_\chi(\sigma)|^p$ depends only on the $\mathcal{Q}_n$ coordinates, conditional Jensen's inequality gives
\[
I_p(g, f_{n,p}) \ge \int_0^\infty \int_{\T^\Pset} |(f_{n,p})_\chi(\sigma)|^p |P_{\mathcal{Q}_n}(g'_\chi(\sigma))|^2\,dm_\Pset(\chi)\,\sigma\,d\sigma = 4^{-n} I_p(g_n, f_{n,p}) \ge 4^n.
\]
This proves part (b) and rules out boundedness (and compactness) of $T_g$ on $\Hp^p$ for every $p \in (0,\infty) \setminus 2\N$.

\emph{Unboundedness at $p = \infty$.}
At each stage $n \ge 1$, let $q_n$ be the homogeneous degree of the finite-dimensional symbol $G_n$ used to construct $g_n$ in Corollary~\ref{cor:block} (with $M = 16^n$ and $A_n = \max_{\pi \in \mathcal{Q}_n} \log \pi$). Write \eqref{eq:f0-g0} as $g_n = \Lambda_{A_n} \widetilde{G}_n$, where the $\beta$-th coefficient of $\widetilde{G}_n$ is that of $G_n$ multiplied by $q_n / (\lambda^{(n)} \cdot \beta)$. Then
\[
R_{\lambda^{(n)}} \widetilde{G}_n = q_n G_n, \qquad B_{\widetilde{G}_n} \le 2 q_n,
\]
since $\lambda_{\max}^{(n)} \le 2$. Applying Lemma~\ref{lem:bernstein-radial} to the fixed polynomial $\widetilde{G}_n$ and letting $p \to \infty$ (where the $L^p$ norm on the finite torus converges to the $L^\infty$ norm and $4^{1/p} \to 1$) gives
\[
q_n \|G_n\|_\infty \le 2 e B_{\widetilde{G}_n} \|\widetilde{G}_n\|_\infty \le 4 e q_n \|\widetilde{G}_n\|_\infty.
\]
Because the prime-power substitution preserves Haar measure, it also preserves the essential supremum norm, so
\[
\|g_n\|_{\Hp^\infty} = \|\widetilde{G}_n\|_\infty \ge (4e)^{-1} \|G_n\|_\infty.
\]
In the proof of Corollary~\ref{cor:block}, the lower bound $A_{0,n}$ supplied to Proposition~\ref{prop:finite-model} is at least $16^n$. Picking any $p_n \in K_n$, Proposition~\ref{prop:finite-model} yields
\[
\|G_n\|_\infty \ge \frac{\|F_n G_n\|_{p_n}}{\|F_n\|_{p_n}} \ge 16^n.
\]
If $g$ belonged to $\Hp^\infty$, then applying the conditional expectation $P_{\mathcal{Q}_n}$ (which is a contraction on $L^\infty(\T^\Pset)$ and satisfies $P_{\mathcal{Q}_n} g = 2^{-n} g_n$ because the prime sets $\mathcal{Q}_j$ are disjoint and $g_j(+\infty) = 0$) would give
\[
\|g\|_{\Hp^\infty} \ge \|P_{\mathcal{Q}_n} g\|_{\Hp^\infty} = 2^{-n} \|g_n\|_{\Hp^\infty} \ge \frac{8^n}{4e}
\]
for every $n \ge 1$, a contradiction. Thus $g \notin \Hp^\infty$. Since the constant polynomial $1$ satisfies $T_g 1 = g \notin \Hp^\infty$, $T_g$ admits no bounded extension to $\Hp^\infty$, completing the proof.
\end{proof}

\begin{proof}[Proof of Corollary~\ref{cor:carleson}]
If $g$ belonged to $\BMOA(\C_0)$, then $T_g$ would be bounded on $\Hp^p$ for all $0 < p < \infty$ by \cite[Theorem 5.3]{BrevigPerfektSeip2019}, contradicting Theorem~\ref{thm:main}. The equivalence for the Carleson embedding $f \mapsto f_\chi(\sigma)$ into $L^p(\T^\infty \times (0,\infty), d\nu_g)$ follows directly from Theorem~\ref{thm:main} combined with \cite[Theorem 5.1 and Section 7.1]{BrevigPerfektSeip2019} and \cite[Theorem 6.2]{ChenWangYuan2026}.
\end{proof}

\section{Applications to Interpolation and Polydiscs}\label{sec:interpolation}

We recall briefly the relevant interpolation notions (see \cite{BerghLofstrom1976, Pisier1992}). For a compatible Banach couple $(X_0, X_1)$, the Peetre $K$-functional is
\[
K(t, x; X_0, X_1) := \inf\bigl\{ \|x_0\|_{X_0} + t \|x_1\|_{X_1} : x = x_0 + x_1,\; x_0 \in X_0,\; x_1 \in X_1 \bigr\}, \qquad t > 0.
\]
For $0 < \theta < 1$ and $1 \le q < \infty$, the Lions--Peetre real interpolation space $(X_0, X_1)_{\theta, q}$ consists of all $x \in X_0 + X_1$ with finite norm
\[
\|x\|_{(X_0, X_1)_{\theta, q}} := \left( \int_0^\infty \bigl( t^{-\theta} K(t, x; X_0, X_1) \bigr)^q \frac{dt}{t} \right)^{1/q},
\]
and $[X_0, X_1]_\theta$ denotes the Calder\'on complex interpolation space. A subcouple $(X_0, X_1)$ of $(Y_0, Y_1)$ (with $X_j$ closed in $Y_j$) is called \emph{$K$-closed} in $(Y_0, Y_1)$ if there exists a constant $C > 0$ such that
\[
K(t, x; X_0, X_1) \le C\, K(t, x; Y_0, Y_1) \qquad (x \in X_0 + X_1,\; t > 0).
\]

\begin{proof}[Proof of Corollary~\ref{cor:interpolation}]
Let $g \in \Hp_0^2 \cap \Hp^2(\mathcal{P}_0)$ be the Dirichlet series constructed in Theorem~\ref{thm:main}. Since $g$ is supported on integers generated by $\mathcal{P}_0$, the operator $T_g$ leaves the closed subspace $\Hp^q(\mathcal{P}_0)$ invariant for every $q$ at which it is bounded. In particular, $T_g$ is bounded on both $\Hp^{2m_0}(\mathcal{P}_0)$ and $\Hp^{2m_1}(\mathcal{P}_0)$.

(a) If $\mathcal{F}$ were an exact linear interpolation functor with $\mathcal{F}(\Hp^{2m_0}(\mathcal{P}_0), \Hp^{2m_1}(\mathcal{P}_0)) = \Hp^p(\mathcal{P}_0)$ up to equivalent norms, then $T_g$ would be bounded on $\Hp^p(\mathcal{P}_0)$, contradicting Theorem~\ref{thm:main}(b) since $f_{n,p} \in \Hp^p(\mathcal{P}_0)$ satisfies $\|f_{n,p}\|_{\Hp^p} = 1$ and $\|T_g f_{n,p}\|_{\Hp^p} \ge 2^n$ for infinitely many $n$.

(b) Let $X_\theta := [\Hp^{2m_0}(\mathcal{P}_0), \Hp^{2m_1}(\mathcal{P}_0)]_\theta$ and $X_{\theta, p} := (\Hp^{2m_0}(\mathcal{P}_0), \Hp^{2m_1}(\mathcal{P}_0))_{\theta, p}$. Via the Bohr lift, the canonical inclusions $\Hp^{2m_j}(\mathcal{P}_0) \hookrightarrow L^{2m_j}(\T^{\mathcal{P}_0}, m_{\mathcal{P}_0})$ ($j = 0, 1$) are isometries. By classical complex and real interpolation of $L^q$ spaces \cite[Theorems 5.1.1 and 5.2.1]{BerghLofstrom1976},
\[
[L^{2m_0}(\T^{\mathcal{P}_0}), L^{2m_1}(\T^{\mathcal{P}_0})]_\theta = L^p(\T^{\mathcal{P}_0}) \quad (\text{isometrically}),
\]
\[
(L^{2m_0}(\T^{\mathcal{P}_0}), L^{2m_1}(\T^{\mathcal{P}_0}))_{\theta, p} = L^p(\T^{\mathcal{P}_0}) \quad (\text{with equivalent norms}).
\]
Interpolating the inclusion maps therefore gives continuous embeddings $X_\theta \hookrightarrow L^p(\T^{\mathcal{P}_0})$ (of norm $\le 1$) and $X_{\theta,p} \hookrightarrow L^p(\T^{\mathcal{P}_0})$ (of norm $C_1 = C_1(m_0, m_1, p) < \infty$). Because $\Hp^{2m_1}(\mathcal{P}_0)$ is dense in both $X_\theta$ and $X_{\theta,p}$ \cite[Theorems 3.4.2 and 4.2.2]{BerghLofstrom1976}, their images lie in the closed subspace $\Hp^p(\mathcal{P}_0)$. Hence
\[
\|h\|_{\Hp^p} \le \|h\|_{X_\theta} \quad (h \in X_\theta), \qquad \|h\|_{\Hp^p} \le C_1 \|h\|_{X_{\theta, p}} \quad (h \in X_{\theta, p}).
\]
On the other hand, from \eqref{eq:stage-bounds} and \eqref{eq:g-def} we have $\|T_g\|_{\Hp^2 \to \Hp^2} \le \sum_{n=1}^\infty 2^{-n} \|T_{g_n}\|_{\Hp^2 \to \Hp^2} \le 2$, so Lemma~\ref{lem:chain-rule}(ii) gives $\|T_g\|_{\Hp^{2m_j} \to \Hp^{2m_j}} \le 2 m_j$ for $j = 0, 1$. By complex and real interpolation \cite[Theorems 3.1.2 and 4.1.2]{BerghLofstrom1976}, $T_g$ is bounded on $X_\theta$ and $X_{\theta,p}$ with operator norms at most
\[
M := (2 m_0)^{1-\theta} (2 m_1)^\theta \le 2 m_1.
\]
Consequently, for every Dirichlet polynomial $f \in \Hp^{2m_1}(\mathcal{P}_0)$,
\[
\|T_g f\|_{\Hp^p} \le \|T_g f\|_{X_\theta} \le M \|f\|_{X_\theta}, \qquad
\|T_g f\|_{\Hp^p} \le C_1 \|T_g f\|_{X_{\theta,p}} \le C_1 M \|f\|_{X_{\theta,p}}.
\]
Testing these inequalities on $f = f_{n,p}$ from Theorem~\ref{thm:main}(b) yields
\[
\|f_{n,p}\|_{X_\theta} \ge \frac{2^n}{M}, \qquad \|f_{n,p}\|_{X_{\theta,p}} \ge \frac{2^n}{C_1 M}
\]
for infinitely many $n$, while $\|f_{n,p}\|_{\Hp^p} = 1$. Since both $M$ and $C_1$ depend only on $m_0, m_1, p$, setting $c := \min\{M^{-1}, (C_1 M)^{-1}\}$ gives a constant independent of the prime set $\mathcal{P}_0$. Finally, if $X_\theta$ (respectively, $X_{\theta,p}$) coincided with $\Hp^p(\mathcal{P}_0)$ as a set, then the continuous bijection $X_\theta \hookrightarrow \Hp^p(\mathcal{P}_0)$ (respectively, $X_{\theta,p} \hookrightarrow \Hp^p(\mathcal{P}_0)$) would be an isomorphism by Banach's open mapping theorem, contradicting the divergence above. Thus both inclusions are strict.

(c) If $(\Hp^{2m_0}(\mathcal{P}_0), \Hp^{2m_1}(\mathcal{P}_0))$ were $K$-closed in $(L^{2m_0}(\T^{\mathcal{P}_0}), L^{2m_1}(\T^{\mathcal{P}_0}))$ with constant $C$, then for every $f \in \Hp^{2m_1}(\mathcal{P}_0)$ we would have
\[
\|f\|_{X_{\theta,p}} \le C \|f\|_{(L^{2m_0}(\T^{\mathcal{P}_0}), L^{2m_1}(\T^{\mathcal{P}_0}))_{\theta,p}} \le C' \|f\|_{\Hp^p},
\]
contradicting the quantitative lower bound in (b).
\end{proof}

\begin{proof}[Proof of Theorem~\ref{thm:polydisc}]
Enumerate the intervals $K_{m,j}$ in \eqref{eq:Kmj} as $K_1, K_2, \dots$. For each $n \ge 1$, apply Proposition~\ref{prop:finite-model} to $K_n$ with lower bound $A_n = 2 \cdot 4^n$ to obtain an integer $\nu_n \ge 1$ and homogeneous analytic polynomials $F_n, G_n$ on $\D^{\nu_n}$ of degrees $r_n$ and $q_n = 2 \ell_n r_n$ ($\ell_n \ge 2$) such that
\[
\|\Teq_{G_n}\|_{H^2(\D^{\nu_n}) \to H^2(\D^{\nu_n})} \le 2, \qquad
\frac{\|\Teq_{G_n} F_n\|_p}{\|F_n\|_p} = \frac{2\ell_n}{2\ell_n + 1} \frac{\|F_n G_n\|_p}{\|F_n\|_p} \ge \frac{4}{5} \cdot 2 \cdot 4^n > 4^n \quad (p \in K_n).
\]
Place the pairs $(F_n, G_n)$ on mutually disjoint finite coordinate blocks $E_n \subset \N$ of $\D^\infty$ with $|E_n| = \nu_n$, leaving an infinite set of unused coordinates $E_\infty := \N \setminus \bigcup_{n=1}^\infty E_n$. To identify the norm of $\Teq_{G_n}$ on $H^2(\D^\infty)$, decompose $H^2(\D^\infty)$ orthogonally according to monomials $z^\alpha$ supported outside $E_n$: each summand $z^\alpha H^2(\D^{E_n})$ is invariant under $\Teq_{G_n}$, and on a component whose $E_n$-output has degree $d$, formula \eqref{eq:Teq-coeff} shows that $\Teq_{G_n}$ acts as the finite-dimensional operator on $H^2(\D^{E_n})$ followed by the diagonal contraction $\frac{d}{d + |\alpha|} \le 1$, while the $\alpha = 0$ summand gives the reverse norm inequality. Hence each $\Teq_{G_n}$ extends to a bounded operator on $H^2(\D^\infty)$ with the same operator norm as on $H^2(\D^{\nu_n})$, and $\|G_n\|_{H^2(\D^\infty)} = \|\Teq_{G_n} 1\|_{H^2(\D^\infty)} \le 2$.

Define $G := \sum_{n=1}^\infty 2^{-n} G_n \in H^2(\D^\infty)$ and its partial sums $G^{(N)} := \sum_{n=1}^N 2^{-n} G_n$. Then $G(0) = 0$ and the operator series $\sum_{n=1}^\infty 2^{-n} \Teq_{G_n}$ converges in operator norm on $H^2(\D^\infty)$. Since $G^{(N)} \to G$ in $H^2(\D^\infty)$, inequality \eqref{eq:Teq-cont} implies $\Teq_{G^{(N)}} U \to \Teq_G U$ in $H^2(\D^\infty)$ for every analytic polynomial $U$, so the operator-norm limit is indeed a bounded extension of $\Teq_G$ as defined in \eqref{eq:Teq-coeff}. To obtain convergence on $H^{2m}(\D^\infty)$, fix an analytic polynomial $U$ and choose a finite coordinate set $E$ containing all the variables of $U$, $G^{(N)}$, and $G^{(M)}$. Applying \eqref{eq:chain-norm-eq} on $\D^E$ and bounding the $H^2(\D^E)$ operator norm by the corresponding full-space norm gives
\[
\bigl\|\Teq_{G^{(N)} - G^{(M)}} U\bigr\|_{H^{2m}(\D^\infty)}
\le m \bigl\|\Teq_{G^{(N)} - G^{(M)}}\bigr\|_{H^2(\D^\infty) \to H^2(\D^\infty)} \|U\|_{H^{2m}(\D^\infty)}.
\]
The bound is independent of $E$. By polynomial density and the operator-norm convergence on $H^2(\D^\infty)$, the partial-sum operators converge in operator norm on $H^{2m}(\D^\infty)$. The continuous inclusion $H^{2m}(\D^\infty) \hookrightarrow H^2(\D^\infty)$ identifies the limit with the extension of $\Teq_G$.

To see that $\Teq_G$ is not compact on $H^{2m}(\D^\infty)$, choose a sequence of distinct coordinate variables $w_j$ ($j \ge 1$) belonging to $E_\infty$. Then $\|w_j\|_{H^{2m}(\D^\infty)} = 1$. For any $i \neq j$, the contractive coordinate projection $P_{E_1 \cup \{w_i\}}$ onto $E_1 \cup \{w_i\}$ annihilates $\Teq_G w_j$ (every term of which contains the factor $w_j$) and maps $\Teq_G w_i$ to $2^{-1} \Teq_{G_1} w_i = \frac{q_1}{2(q_1 + 1)} G_1 w_i$. Therefore
\[
\|\Teq_G w_i - \Teq_G w_j\|_{H^{2m}(\D^\infty)} \ge \|P_{E_1 \cup \{w_i\}}(\Teq_G w_i - \Teq_G w_j)\|_{H^{2m}(\D^\infty)} = \frac{q_1}{2(q_1+1)} \|G_1\|_{H^{2m}(\D^\infty)} > 0
\]
for all $i \neq j$, so $(\Teq_G w_j)$ has no convergent subsequence in $H^{2m}(\D^\infty)$.

Fix $p \in (0,\infty) \setminus 2\N$ and $n$ with $p \in K_n$. Choose an integer $m \ge 1$ such that $2m \ge p$. Since $F_n$ is a polynomial and $\Teq_G$ is bounded on $H^{2m}(\D^\infty)$, we have $\Teq_G F_n \in H^{2m}(\D^\infty) \subseteq H^p(\D^\infty)$. Applying the contractive coordinate projection $P_{E_n}$ on $H^p(\D^\infty)$, we obtain
\[
\frac{\|\Teq_G F_n\|_{H^p(\D^\infty)}}{\|F_n\|_{H^p(\D^\infty)}} \ge \frac{\|P_{E_n} \Teq_G F_n\|_{H^p(\D^\infty)}}{\|F_n\|_{H^p(\D^\infty)}} = 2^{-n} \frac{\|\Teq_{G_n} F_n\|_p}{\|F_n\|_p} > 2^n,
\]
showing that $\Teq_G$ is unbounded on $H^p(\D^\infty)$. Finally, for $p = \infty$, picking any $p_n \in K_n$ in Proposition~\ref{prop:finite-model} (with $A_n = 2 \cdot 4^n$) gives $\|G_n\|_\infty \ge \|F_n G_n\|_{p_n} / \|F_n\|_{p_n} \ge 2 \cdot 4^n$. If $G$ belonged to $H^\infty(\D^\infty)$, then the conditional expectation $P_{E_n}$ (a contraction on $L^\infty(\T^\infty)$ with $P_{E_n} G = 2^{-n} G_n$) would yield $\|G\|_{H^\infty(\D^\infty)} \ge 2^{-n} \|G_n\|_\infty \ge 2 \cdot 2^n$ for all $n \ge 1$, a contradiction. Thus $G \notin H^\infty(\D^\infty)$, and since $\Teq_G 1 = G$, $\Teq_G$ admits no bounded extension to $H^\infty(\D^\infty)$.
\end{proof}

We now record how the finite radial Volterra models of Proposition~\ref{prop:finite-model} directly witness the divergence of finite-polydisc interpolation constants. For sharp exponential lower bounds on endpoint-normalized operator constants---which by complex and real interpolation yield exponential lower bounds for both identity-embedding constants below---see \cite[Theorem 3.1]{Andersson2026}.

\begin{proposition}\label{prop:finite-polydisc-interp}
For all integers $1 \le m_0 < m_1$ and every non-even $p \in (2m_0, 2m_1) \setminus 2\N$ with $\frac{1}{p} = \frac{1-\theta}{2m_0} + \frac{\theta}{2m_1}$, the norms of the identity embeddings
\[
\Id : H^p(\D^\nu) \longrightarrow [H^{2m_0}(\D^\nu), H^{2m_1}(\D^\nu)]_\theta, \qquad
\Id : H^p(\D^\nu) \longrightarrow (H^{2m_0}(\D^\nu), H^{2m_1}(\D^\nu))_{\theta,p}
\]
are nondecreasing in $\nu$ and diverge to $+\infty$ as $\nu \to \infty$.
\end{proposition}

\begin{proof}
Fix $1 \le m_0 < m_1$ and $p \in (2m_0, 2m_1) \setminus 2\N$, and denote by $C_{\mathrm{c}}(\nu)$ and $C_{\mathrm{r}}(\nu)$ the norms of the identity maps from $H^p(\D^\nu)$ into $[H^{2m_0}(\D^\nu), H^{2m_1}(\D^\nu)]_\theta$ and $(H^{2m_0}(\D^\nu), H^{2m_1}(\D^\nu))_{\theta,p}$, respectively. For any $\nu' \ge \nu$, the natural coordinate inclusion $\iota : H^q(\D^\nu) \hookrightarrow H^q(\D^{\nu'})$ and the projection $\pi : H^q(\D^{\nu'}) \to H^q(\D^\nu)$ setting the last $\nu' - \nu$ variables to $0$ are contractions for every $q > 0$ with $\pi \circ \iota = \Id$. By interpolation, $\pi$ is also a contraction between the corresponding interpolation spaces on $\D^{\nu'}$ and $\D^\nu$, so for every $f \in H^p(\D^\nu)$,
\begin{align*}
\|f\|_{[H^{2m_0}(\D^\nu), H^{2m_1}(\D^\nu)]_\theta}
&= \|\pi(\iota f)\|_{[H^{2m_0}(\D^\nu), H^{2m_1}(\D^\nu)]_\theta} \\
&\le \|\iota f\|_{[H^{2m_0}(\D^{\nu'}), H^{2m_1}(\D^{\nu'})]_\theta}
\le C_{\mathrm{c}}(\nu') \|f\|_{H^p(\D^\nu)},
\end{align*}
showing that $C_{\mathrm{c}}(\nu) \le C_{\mathrm{c}}(\nu')$. The exact same argument gives $C_{\mathrm{r}}(\nu) \le C_{\mathrm{r}}(\nu')$.

Now let $m := \lfloor p/2 \rfloor$ and $K := \{p\} \subset (2m, 2m+2)$. Given any $A > 0$, Proposition~\ref{prop:finite-model} produces $\nu \ge 1$ and homogeneous polynomials $F, G$ on $\D^\nu$ with $\|\Teq_G\|_{H^2(\D^\nu) \to H^2(\D^\nu)} \le 2$ and $\|\Teq_G F\|_p \ge \frac{4}{5} A \|F\|_p$. By Lemma~\ref{lem:chain-rule}(i), $\|\Teq_G\|_{H^{2m_j}(\D^\nu) \to H^{2m_j}(\D^\nu)} \le 2 m_j$ for $j = 0, 1$. Interpolating $\Teq_G$ gives
\[
\|\Teq_G\|_{[H^{2m_0}(\D^\nu), H^{2m_1}(\D^\nu)]_\theta} \le (2m_0)^{1-\theta} (2m_1)^\theta \le 2 m_1,
\]
and likewise $\|\Teq_G\|_{(H^{2m_0}(\D^\nu), H^{2m_1}(\D^\nu))_{\theta,p}} \le 2 m_1$. Moreover, the norm of the embedding
\[
(L^{2m_0}(\T^\nu), L^{2m_1}(\T^\nu))_{\theta,p} \hookrightarrow L^p(\T^\nu)
\]
is bounded by a constant $C_1 = C_1(m_0, m_1, p)$ independent of the measure space, hence independent of $\nu$ \cite[Theorem 5.2.1]{BerghLofstrom1976}. Therefore
\[
\frac{4}{5} A \|F\|_p \le \|\Teq_G F\|_p \le 2 m_1 \|F\|_{[H^{2m_0}(\D^\nu), H^{2m_1}(\D^\nu)]_\theta} \le 2 m_1 C_{\mathrm{c}}(\nu) \|F\|_p,
\]
and $\frac{4}{5} A \|F\|_p \le 2 m_1 C_1 C_{\mathrm{r}}(\nu) \|F\|_p$. Thus $C_{\mathrm{c}}(\nu) \ge \frac{2A}{5m_1}$ and $C_{\mathrm{r}}(\nu) \ge \frac{2A}{5 m_1 C_1}$. Since $A > 0$ was arbitrary and both sequences are nondecreasing in $\nu$, we conclude that $\lim_{\nu \to \infty} C_{\mathrm{c}}(\nu) = \lim_{\nu \to \infty} C_{\mathrm{r}}(\nu) = +\infty$.
\end{proof}

\subsection*{Concluding remarks and an open problem}

We close with a methodological remark on Corollary~\ref{cor:interpolation} and a natural open problem suggested by Theorem~\ref{thm:main}.

\begin{enumerate}
\item \emph{Limitations of Volterra operators at integer multiples of an endpoint.} Corollary~\ref{cor:interpolation} witnesses failure of interpolation between $\Hp^{2m_0}$ and $\Hp^{2m_1}$ at every non-even intermediate exponent $p \in (2m_0, 2m_1) \setminus 2\N$. Whenever an intermediate exponent $p$ is a positive integer multiple of the left endpoint $p_0$, the argument ``bounded at both endpoints yet unbounded at $p$'' cannot be realized by a Volterra operator $T_g$ (nor by the associated Carleson embedding): indeed, the identity $I_{mp_0}(g, f) = I_{p_0}(g, f^m)$ together with \cite[Theorem 5.1 and (5.10)]{BrevigPerfektSeip2019} shows that boundedness of $T_g$ on $\Hp^{p_0}$ automatically forces boundedness on $\Hp^{m p_0}$ for every $m \in \N$. For instance, between $2$ and $6$ at the intermediate exponent $p = 4$ (where $\frac{1}{4} = \frac{1-\theta}{2} + \frac{\theta}{6}$ gives $\theta = \frac{3}{4}$), interpolation is known to fail---$[\Hp^2, \Hp^6]_{3/4} \neq \Hp^4$---by the abstract exotic-operator construction of Andersson \cite[Corollary 1.2]{Andersson2026}. This failure cannot be witnessed by a Volterra operator that is bounded on both $\Hp^2$ and $\Hp^6$ and unbounded on $\Hp^4$. By contrast, an even intermediate exponent that is not an integer multiple of either endpoint---such as $p = 6$ between $4$ and $8$---is not excluded by this obstruction; indeed, a symbol with $E(g) = 4\N$ would witness failure of interpolation at $p = 6$ between $\Hp^4$ and $\Hp^8$.

\item \emph{Other sets of boundedness exponents.} Recall that $E(g)$ denotes the set of finite positive exponents at
which $T_g$ is bounded. For $g \in \Hp_0^2$, the identity
$I_{mp}(g,f)=I_p(g,f^m)$ and
\cite[Theorem 5.1 and (5.10)]{BrevigPerfektSeip2019}
show that $E(g)$ is closed under multiplication by positive integers. Theorem~\ref{thm:main} realizes $E(g) = 2\N$. It remains an open problem whether there exists a symbol $g \in \Hp_0^2$ such that $E(g) = 4\N$ (in particular, with $T_g$ bounded on $\Hp^4$ yet unbounded on $\Hp^2$), or more generally $E(g) = p_0 \N$ for an arbitrary $p_0 > 0$. While the Laguerre weights of Section~\ref{sec:laguerre} can easily be adapted to produce a gain at $p=2$, controlling the full operator norm directly on the non-Hilbert space $\Hp^4$---where the residue-class blocks $\mathcal{H}_{n_*}$ of Section~\ref{sec:transfer} are no longer orthogonal---presents a genuinely new obstacle.
\end{enumerate}

\subsection*{Formal verification}

The results of this paper have been formalized in the Lean~4 proof assistant
with Mathlib (Lean and Mathlib v4.24.0). The formalization covers
Theorems~\ref{thm:main} and~\ref{thm:polydisc},
Corollaries~\ref{cor:carleson} and~\ref{cor:interpolation},
Proposition~\ref{prop:finite-polydisc-interp}, and the auxiliary results of
Sections~\ref{sec:prelim}--\ref{sec:transfer}, including the endpoint
$p=\infty$. It contains no \texttt{sorry} and depends only on Lean's standard
axioms \texttt{propext}, \texttt{Classical.choice} and \texttt{Quot.sound}.
Two kinds of external input enter as explicit hypotheses rather than being
reproved. In Corollary~\ref{cor:carleson}, these are the Carleson-embedding
and BMOA criteria of \cite{BrevigPerfektSeip2019} and the vanishing Carleson
criterion of \cite{ChenWangYuan2026}. In Corollary~\ref{cor:interpolation}
and Proposition~\ref{prop:finite-polydisc-interp}, complex and real
interpolation are accessed through an interface of exact interpolation
methods satisfying the classical identifications for $L^q$ spaces
\cite{BerghLofstrom1976}; the Peetre $K$-functional, the Lions--Peetre norm
and $K$-closedness are defined directly. In two places the formal proof
departs from the text: Lemma~\ref{lem:laguerre}(ii) is proved via the
commutator and normal-ordering structure of Remark~\ref{rem:commutator}, and
the uniform gain in Lemma~\ref{lem:laguerre}(iii) uses a Lindeberg
replacement argument instead of the central limit theorem.
The Lean~4 source code is available from the authors upon request.

\subsection*{Declaration of generative AI use}

During the preparation of this work, the authors used large language model
tools (Google Gemini, OpenAI GPT/Codex and Anthropic Claude) for literature
checks, for drafting and checking the presentation of selected proof details
(including the argument at the endpoint $p=\infty$), and for language and
consistency editing. The Lean formalization described above was generated
with the assistance of OpenAI Codex; its correctness is checked by the Lean
kernel, and the authors verified that the formal definitions and theorem
statements agree with those of the paper. The authors checked all
mathematical arguments, computations and citations, revised the material as
needed, and take full responsibility for the content of the manuscript.


\begin{thebibliography}{99}

\bibitem{AlemanCima2001}
A.~Aleman and J.~A.~Cima,
\emph{An integral operator on $H^p$ and Hardy's inequality},
J. Anal. Math. \textbf{85} (2001), 157--176.

\bibitem{AlemanSiskakis1995}
A.~Aleman and A.~G.~Siskakis,
\emph{An integral operator on $H^p$},
Complex Variables Theory Appl. \textbf{28} (1995), 149--158.

\bibitem{Andersson2026}
V.~Andersson,
\emph{Exotic operators on the Hardy spaces of the infinite-dimensional torus},
preprint (2026), arXiv:2609.12859.

\bibitem{Bayart2002}
F.~Bayart,
\emph{Hardy spaces of Dirichlet series and their composition operators},
Monatsh. Math. \textbf{136} (2002), 203--236.

\bibitem{BayartMastylo2019}
F.~Bayart and M.~Masty\l o,
\emph{Interpolation of Hardy spaces of Dirichlet series},
J. Funct. Anal. \textbf{277} (2019), no.~3, 786--805.

\bibitem{BerghLofstrom1976}
J.~Bergh and J.~L\"ofstr\"om,
\emph{Interpolation Spaces. An Introduction},
Grundlehren der mathematischen Wissenschaften, Vol.~223, Springer-Verlag, Berlin--New York, 1976.

\bibitem{BondarenkoBrevigSaksmanSeip2019}
A.~Bondarenko, O.~F.~Brevig, E.~Saksman and K.~Seip,
\emph{Linear space properties of $H^p$ spaces of Dirichlet series},
Trans. Amer. Math. Soc. \textbf{372} (2019), 6677--6702.

\bibitem{BrevigPerfekt2016}
O.~F.~Brevig and K.-M.~Perfekt,
\emph{Weak product spaces of Dirichlet series},
Integral Equations Operator Theory \textbf{86} (2016), 453--473; Correction, ibid. \textbf{95} (2023), Paper No.~16, 9 pp.

\bibitem{BrevigPerfektSeip2019}
O.~F.~Brevig, K.-M.~Perfekt and K.~Seip,
\emph{Volterra operators on Hardy spaces of Dirichlet series},
J. Reine Angew. Math. \textbf{754} (2019), 179--223.

\bibitem{ChenWang2023}
J.~Chen and M.~Wang,
\emph{Integration operators on spaces of Dirichlet series},
Acta Math. Sin. (Engl. Ser.) \textbf{39} (2023), 1919--1938.

\bibitem{ChenWangYuan2025}
J.~Chen, M.~Wang and Z.~Yuan,
\emph{Area operators on Hardy spaces of Dirichlet series},
Studia Math. \textbf{285} (2025), 183--202.

\bibitem{ChenWangYuan2026}
J.~Chen, M.~Wang and Z.~Yuan,
\emph{Area operators on Hardy spaces of Dirichlet series II: Counterexamples and compactness criteria},
preprint (2026), arXiv:2609.06033v3.

\bibitem{HedenmalmLindqvistSeip1997}
H.~Hedenmalm, P.~Lindqvist and K.~Seip,
\emph{A Hilbert space of Dirichlet series and systems of dilated functions in $L^2(0,1)$},
Duke Math. J. \textbf{86} (1997), 1--37.

\bibitem{Jones1983}
P.~W.~Jones,
\emph{On interpolation between $H^1$ and $H^\infty$},
in \emph{Interpolation Spaces and Allied Topics in Analysis (Lund, 1983)}, Lecture Notes in Math., Vol.~1070, Springer, Berlin, 1984, pp.~143--151.

\bibitem{Pisier1992}
G.~Pisier,
\emph{Interpolation between $H^p$ spaces and non-commutative generalizations. I},
Pacific J. Math. \textbf{155} (1992), 341--368.

\bibitem{Pommerenke1977}
Ch.~Pommerenke,
\emph{Schlichte Funktionen und analytische Funktionen von beschr\"ankter mittlerer Oszillation},
Comment. Math. Helv. \textbf{52} (1977), 591--602.

\bibitem{QueffelecQueffelec2020}
H.~Queff\'elec and M.~Queff\'elec,
\emph{Diophantine Approximation and Dirichlet Series},
second edition, Texts and Readings in Mathematics, Vol.~80, Hindustan Book Agency, New Delhi; Springer, Singapore, 2020.

\end{thebibliography}
\end{document}